\documentclass{amsart}
\usepackage[T1]{fontenc}
\usepackage[utf8]{inputenc}
\usepackage{lmodern}
\usepackage{amssymb,mathrsfs,bm}
\usepackage{graphicx,booktabs,subcaption,enumitem}
\usepackage[hidelinks]{hyperref}

\theoremstyle{plain}
\newtheorem{theorem}{Theorem}[section]
\newtheorem{lemma}[theorem]{Lemma}
\newtheorem{corollary}[theorem]{Corollary}
\newtheorem{proposition}[theorem]{Proposition}
\theoremstyle{definition}

\newtheorem{assumption}[theorem]{Assumption}
\theoremstyle{remark}
\newtheorem{remark}[theorem]{Remark}
\numberwithin{equation}{section}

\setlist[enumerate]{itemsep=2pt,topsep=3pt,parsep=0pt}
\newcommand{\bxi}{\mbox{\boldmath{$\xi$}}}
\newcommand{\dd}{\mathrm{d}}

\title[Quantitative error analysis of RaNNs for elliptic surface PDEs]{Quantitative Error Analysis of Randomized Neural Networks for Elliptic Surface PDEs}
\author[J. Sun]{Jingbo Sun}
\address{School of Mathematics and Statistics, Xi'an Jiaotong University, Xi'an, Shaanxi 710049, P.R. China}
\email{jingbosun@xjtu.edu.cn}
\author[F. Wang]{Fei Wang}
\address{School of Mathematics and Statistics \& State Key Laboratory of Multiphase Flow in Power Engineering, Xi'an Jiaotong University, Xi'an, Shaanxi 710049, P.R. China}
\email{feiwang.xjtu@xjtu.edu.cn}
\thanks{This work was supported by the National Natural Science Foundation of China (Grant No. 92470115)
and the China Postdoctoral Science Foundation (Grant No. 2025M783132).}
\date{}
\hypersetup{pdftitle={Quantitative Error Analysis of Randomized Neural Networks for Elliptic Surface PDEs},pdfauthor={Jingbo Sun and Fei Wang}}

\begin{document}
\begin{abstract}
We analyze how residual minimization translates into physical accuracy for randomized neural network discretizations of elliptic equations on closed surfaces. On a fixed patch decomposition, PDE residuals and jumps in values and intrinsic conormal derivatives control the physical $L^2$ error with a width-independent stability constant. Under the stated representation and coefficient-class assumptions, differentiated approximation and a block least-squares inequality yield finite-sample bounds retaining bandwidth dependence and the empirical optimization gap. For ambient networks, we bound $H^2$ errors of exact-surface restrictions and $L^2$ errors of lifted values. The geometry bounds separate location, normal, and curvature errors and establish sufficient conditions for preserving the derived convergence rates. At fixed weighted coefficient radius, the network-dependent location term in the squared-error bound carries an additional factor quadratic in bandwidth. The analysis covers transported exact-area sampling and, with uniform surface-Jacobian bounds, direct reconstructed-area sampling. Numerical studies distinguish continuous geometric bias from numerical error. They also show limited gains in restriction graph accuracy from increasing width and sample size on coarse geometry, even when lifted $L^2$ accuracy improves.
\end{abstract}
\maketitle

\section{Introduction}\label{sec:intro}
Partial differential equations on surfaces model diffusion, transport, phase transitions, and mechanics. Their discretization couples the differential operator to the geometry. Established approaches include surface finite elements, kernel methods, and embedded methods (\cite{Dziuk2007fem,Dziuk2013fem,Fuselier2013rfm,Ruuth2008close,Shankar2020rbf,Wendland2020rbf}). Neural methods address static and evolving surfaces (\cite{Fang2019sur_pinn,Hu2024pinn,Tang2022sur_pinn}), and surface reconstruction has been combined with physics-informed networks for point-cloud data (\cite{Ryu2025pointcloud}). In a randomized neural network (RaNN), hidden parameters are frozen after sampling, so strong residual collocation for a linear PDE is linear least squares in the output coefficients (\cite{Chen2022rfm,Dong2021locELM,Dwivedi2020elm,Shang2022DeepPetrov,Sun2024lrnndg}).

Barron~(\cite{Barron1993}) established Fourier-based approximation estimates for sigmoidal networks. Rahimi and Recht~(\cite{RahimiRecht2008}) studied approximation and learning with fixed random nonlinear features.

A quantitative surface analysis must connect the residual to physical error while accounting for geometric inputs. Independently randomized patch networks require transmission across artificial interfaces. An ambient network has compatible traces automatically, but its residual uses normals and curvature, and reconstructed geometry can alter the collocation measure.

Hu and Wu (\cite{HuWu2026}) established differentiated $\tanh$ approximation and fast generalization estimates for Euclidean elliptic interface problems. We use their approximation representation and classical duality and elliptic regularity tools. Our contribution combines intrinsic transmission stability with operator and measure consistency for supplied reconstructed geometry:

\begin{enumerate}
\item \textbf{Width-independent intrinsic transmission stability.} On a fixed surface and patch decomposition, PDE residuals and jumps in values and intrinsic conormal derivatives control the physical $L^2(\Gamma)$ error, with the usual mean normalization for the Poisson problem. The stability constant is independent of network width and feature realization, without a discrete trace-inverse inequality.
\item \textbf{Finite-sample physical error bounds.} On prescribed coefficient classes, we combine differentiated random-feature approximation with a block least-squares oracle inequality to obtain finite-sample physical error bounds. These retain explicit dependence on bandwidth, widths, sample sizes, and the empirical optimization gap. Shared interface samples and dependence across blocks are allowed, with independent sampling within each block.
\item \textbf{Geometric consistency and bandwidth coupling.} For ambient networks, we control restriction errors in $H^2(\Gamma)$ and lifted-value errors in $L^2(\Gamma)$, separating location, normal, and curvature contributions. The location term $q^2C_B^2\varepsilon_X^2$ in the squared-error bound makes the additional bandwidth dependence explicit at fixed weighted coefficient radius. 
The resulting bounds identify sufficient conditions on geometric accuracy for retaining the convergence rates obtained with exact geometry.
Transported exact-area and direct reconstructed-area sampling admit bounds of the same form. The latter requires uniform surface-Jacobian bounds, with area distortion entering the equivalence constants.
\end{enumerate}

The finite-sample estimates rely on the representation and coefficient-class assumptions specified below, with additional uniformity conditions required for the balanced convergence rates. We also establish a deterministic residual estimate for individual fitted ambient networks without coefficient constraints, using residual information evaluated on the reference geometry.

The fixed-bandwidth experiments examine accuracy, sampling, and geometric consistency. An analytic sphere family separates continuous geometric bias from numerical error. Paired torus comparisons distinguish the effects of geometry, width, and sample size on restriction and lifted-value errors. Point-cloud tests assess how estimated geometric fields affect the residual of the same fitted network.

Section~\ref{sec:static_surface} defines the surface formulations and trial spaces. Sections~\ref{subsec:param-analysis} and~\ref{sec:sampling-analysis} establish patchwise stability, approximation, and sampling estimates. Section~\ref{sec:geometry} treats ambient networks and reconstructed geometry, and Section~\ref{sec:ex} reports the numerical studies. Appendix~\ref{app:conditional-H2} gives a finite-dimensional broken-$H^2$ stability refinement.

\section{Surface formulations and randomized trial spaces}\label{sec:static_surface}
We consider the normalized Poisson problem
\begin{equation}\label{eq:model-poisson}
 -\Delta_\Gamma u^\ast=f,\qquad
 \int_\Gamma f\,\dd s=\int_\Gamma u^\ast\,\dd s=0
\end{equation}
on a closed, connected $C^3$ surface $\Gamma\subset\mathbb R^3$, with $f\in L^2(\Gamma)$. The coercive reaction--diffusion case is covered by Corollary~\ref{cor:general-elliptic}. A one-hidden-layer randomized neural network has the form
\begin{equation}\label{eq:generic-rann}
 v_M(y)=\sum_{m=1}^M a_m\rho(\omega_m\cdot y+b_m).
\end{equation}
The hidden parameters are drawn once and frozen, so strong-form collocation for a linear PDE is linear least squares in the output coefficients. We use $\rho=\tanh$ in the quantitative analysis.

\subsection{Patch and embedded formulations}\label{subsec:param-approaches}
Fix a finite nonoverlapping regular patch decomposition
\begin{equation}\label{eq:patch-decomp}
 \Gamma=\bigcup_{i=1}^J\Gamma_i,\qquad
 \Gamma_i=X_i(\overline D_i),\quad \Gamma_i^\circ=X_i(D_i),\qquad
 \Gamma_i^\circ\cap\Gamma_j^\circ=\emptyset\quad(i\ne j).
\end{equation}
Each $D_i\subset\mathbb R^2$ is a bounded $C^{1,1}$ or polygonal, piecewise-$C^{1,1}$ domain. The map $X_i$ is $C^3$ with rank two on a neighborhood of $\overline D_i$ and is one-to-one on $\overline D_i$. Every positive-length boundary segment is paired with exactly one neighbor, apart from finitely many junction points. The parameter edges are regular $C^{1,1}$ segments and their transition maps are bi-Lipschitz. All constants below may depend on this fixed decomposition, but not on network widths or sample sizes.

Set $J_i=DX_i$, $g_i=J_i^\top J_i=(g^{(i)}_{\alpha\beta})$, $G_i=\det g_i$, and $g_i^{-1}=(g_i^{\alpha\beta})$. Regularity and compactness give uniform metric bounds $c_g|\zeta|^2\le\zeta^\top g_i\zeta\le C_g|\zeta|^2$. Thus physical and parameter norms are equivalent. In particular, $\dd s=\sqrt{G_i}\,\dd\bxi$, and the pullback of $-\Delta_\Gamma$ (\cite{Dziuk2013fem}) is
\begin{equation}\label{eq:opGi}
 \mathcal G_i v
 =-\frac1{\sqrt{G_i}}\partial_{\xi_\alpha}
 \left(\sqrt{G_i}\,g_i^{\alpha\beta}\partial_{\xi_\beta}v\right),
 \qquad
 (-\Delta_\Gamma u)\circ X_i=\mathcal G_i(u\circ X_i).
\end{equation}
Repeated Greek indices range over $\{1,2\}$.

Let $\mathcal E$ be the set of physical interfaces. Choose an orientation $i(e),j(e)$ for each interface and write $\phi_{ji}^e=X_j^{-1}\circ X_i$ for its edge transition. If $\nu_{i,e}$ is the outward unit normal to the parameter edge, the outward surface conormal and its derivative are
\begin{equation}\label{eq:conormal-coordinate}
 \mu_{i,e}=\frac{J_i g_i^{-1}\nu_{i,e}}
 {(\nu_{i,e}^{\top}g_i^{-1}\nu_{i,e})^{1/2}},
 \qquad
 \partial_{\mu_{i,e}}v_i=
 \frac{\nu_{i,e}^{\top}g_i^{-1}\nabla_\xi v_i}
 {(\nu_{i,e}^{\top}g_i^{-1}\nu_{i,e})^{1/2}}.
\end{equation}
On $\partial_eD:=X_{i(e)}^{-1}(e)$ define
\[
 \delta_e^0(\bm v)=v_i-v_j\circ\phi_{ji}^e,\qquad
 \delta_e^\mu(\bm v)=
 \partial_{\mu_{i,e}}v_i+
 (\partial_{\mu_{j,e}}v_j)\circ\phi_{ji}^e,\qquad
 \mathcal B_e\bm v=(\delta_e^0,\delta_e^\mu).
\]
The plus sign in the flux jump reflects the opposite outward conormals. After physical identification these jumps are denoted by $[v]_e$ and $[\partial_\mu v]_e$.

For independently randomized patches set
\[
 \mathcal N_i^{\rm par}
 =\operatorname{span}\{\rho(\omega_{i,m}\cdot\bxi+b_{i,m})
 :m=1,\ldots,M_i\},\qquad
 \bm{\mathcal N}^{\rm par}_{\bm M}=\prod_i\mathcal N_i^{\rm par}.
\]
The coupled strong formulation is
\begin{subequations}\label{m_ti_par_bc}
\begin{align}
 \mathcal G_i u_i&=\tilde f_i:=f\circ X_i&&\text{in }D_i,\\
 \mathcal B_e\bm u&=0&&\text{on }\partial_eD.
\end{align}
\end{subequations}
These intrinsic transmission conditions are generated by Green's identity; they are invariant under reparametrization.

Alternatively, use one ambient network $\hat u(x)=\sum_{m=1}^M a_m\rho(\omega_m\cdot x+b_m)$ and set $u_i=\hat u\circ X_i$. Its values and intrinsic first derivatives are single-valued, so both jumps vanish identically. Only
\begin{equation}\label{no_boundary}
 \mathcal G_i(\hat u\circ X_i)=\tilde f_i\qquad\text{in }D_i
\end{equation}
is collocated, with shared output coefficients.

\begin{remark}[Normalization]\label{rem:const-shift}
For the Poisson problem define $\Pi_0^\Gamma v=v-|\Gamma|^{-1}\int_\Gamma v\,\dd s$. For a broken function, $\Pi_0\bm v$ subtracts the same physical mean from every patch. This shift minimizes the $L^2$ error relative to the mean-zero exact solution over all constant shifts. It need not remain in the raw feature span.
\end{remark}

\section{Stability and randomized approximation}\label{subsec:param-analysis}
Throughout this section, let $u^\ast$ solve~\eqref{eq:model-poisson} and set $\bm u^\ast=(u^\ast\circ X_i)_{i=1}^J$.

Write $\mathcal D=\{D_i\}_{i=1}^J$. For broken functions set $\|\bm v\|_{\bm C^k}^2=\sum_i\|v_i\|_{C^k(\overline D_i)}^2$ and $\|\bm v\|_{\bm H^2}^2=\sum_i\|v_i\|_{H^2(D_i)}^2$. The physical $L^2$ norm is
\[
 \|\bm v\|_{0,\mathcal A}^2
 =\sum_i\|v_i\circ X_i^{-1}\|_{L^2(\Gamma_i)}^2.
\]

\subsection{Loss and transmission stability}
For fixed $\eta_0,\eta_1>0$ define the population loss
\begin{equation}\label{eq:J-quant-atlas}
 \mathcal J_{\mathcal A}(\bm v)
 =\sum_i\|\mathcal G_iv_i-\tilde f_i\|_{L^2(D_i)}^2
 +\sum_{e\in\mathcal E}\left(
 \eta_0\|\delta_e^0(\bm v)\|_{L^2(\partial_eD)}^2+
 \eta_1\|\delta_e^\mu(\bm v)\|_{L^2(\partial_eD)}^2\right).
\end{equation}
Draw $N_i$ uniform samples in each $D_i$ and $N_e$ normalized arc-length samples on each parameter edge. Samples are i.i.d. within each block and independent of the hidden features; different blocks need not be independent. At an interface, both residuals use the same sample and form the vector block
\begin{equation}\label{eq:interface-vector-block}
 R_e(\bm v)=
 \big(\sqrt{\eta_0}\delta_e^0(\bm v),
      \sqrt{\eta_1}\delta_e^\mu(\bm v)\big)^\top.
\end{equation}
The corresponding empirical loss is
\begin{equation}\label{eq:Jhat-quant-atlas}
 \widehat{\mathcal J}_{\mathcal A}(\bm v)
 =\sum_i\frac{|D_i|}{N_i}\sum_{n=1}^{N_i}
 |\mathcal G_i v_i(\bxi_{i,n})-\tilde f_i(\bxi_{i,n})|^2
 +\sum_e\frac{|\partial_eD|}{N_e}\sum_{n=1}^{N_e}
 \|R_e(\bm v)(\bxi_{e,n})\|_2^2.
\end{equation}
Since the operators and jumps annihilate a common constant,
\begin{equation}\label{eq:loss-invariant-mean}
 \mathcal J_{\mathcal A}(\Pi_0\bm v)=\mathcal J_{\mathcal A}(\bm v),
 \qquad
 \widehat{\mathcal J}_{\mathcal A}(\Pi_0\bm v)
 =\widehat{\mathcal J}_{\mathcal A}(\bm v).
\end{equation}
We therefore optimize in the feature span and impose the zero-mean condition afterward.

The analysis also applies to losses defined using surface area on patches and physical arc length on interfaces. The corresponding Jacobian weights are uniformly bounded above and below by positive constants, so the estimates change only through geometry-dependent constants. This gives the weighted loss used in Section~\ref{sec:ex}.

\begin{theorem}[Patchwise $L^2$ transmission stability]\label{thm:atlas-L2-stability}
If $\bm w\in\prod_iH^2(D_i)$ has zero physical mean, then
\begin{equation}\label{eq:atlas-L2-stability}
 \|\bm w\|_{0,\mathcal A}
 \le C_{\rm st}\left[
 \sum_i\|\mathcal G_iw_i\|_{L^2(D_i)}^2+
 \sum_e\left(\|\delta_e^0(\bm w)\|_{L^2(\partial_eD)}^2+
 \|\delta_e^\mu(\bm w)\|_{L^2(\partial_eD)}^2\right)
 \right]^{1/2}.
\end{equation}
The constant depends only on the fixed geometry.
\end{theorem}
\begin{proof}
Let $w$ be the broken physical function and solve $-\Delta_\Gamma z=w$ with zero mean. Closed-surface elliptic regularity gives $\|z\|_{H^2(\Gamma)}\le C\|w\|_{L^2(\Gamma)}$. Green's second identity on the patches yields
\[
 \|w\|_{L^2(\Gamma)}^2
 =\sum_i(-\Delta_\Gamma w_i,z)_{\Gamma_i}
 +\sum_e\langle[\partial_\mu w]_e,z\rangle_e
 -\sum_e\langle[w]_e,\partial_{\mu_e}z\rangle_e.
\]
For every interface, $\|z\|_{L^2(e)}+\|\partial_{\mu_e}z\|_{L^2(e)} \le C\|z\|_{H^2(\Gamma)}$. Cauchy--Schwarz and the equivalence of physical and parameter measures bound the right-hand side by the bracketed residual norm times $C\|w\|_{L^2(\Gamma)}$. Division proves the result; the case $w=0$ is immediate.
\end{proof}

\begin{corollary}[Residual-to-error estimate]\label{cor:atlas-residual-L2}
For every $\bm v\in\prod_iH^2(D_i)$,
\begin{equation}\label{eq:atlas-residual-error}
 \|\Pi_0\bm v-\bm u^\ast\|_{0,\mathcal A}^2
 \le C\mathcal J_{\mathcal A}(\bm v).
\end{equation}
\end{corollary}
\begin{proof}
Apply Theorem~\ref{thm:atlas-L2-stability} to $\Pi_0\bm v-\bm u^\ast$ and use \eqref{eq:loss-invariant-mean}.
\end{proof}

\subsection{Randomized \texorpdfstring{$C^2$}{C2} approximation}
For a bounded $D\subset\mathbb R^d$ define the spectral Barron norm
\[
 \|v\|_{B^s(D)}
 =\inf_{v_E|_D=v}\int_{\mathbb R^d}
 (1+\|\omega\|_1)^s|\widehat v_E(\omega)|\,\dd\omega,
\]
where $\widehat v_E$ denotes the Fourier transform of $v_E$, and the infimum is taken over all integrable extensions $v_E$ of $v$ to $\mathbb R^d$~\cite{HuWu2026}. Write $\mathcal B_{\mathcal A}^4(\Gamma) =\{u:u\circ X_i\in B^4(D_i)\ \forall i\}$, with $\|u\|_{\mathcal B_{\mathcal A}^4}^2 =\sum_i\|u\circ X_i\|_{B^4(D_i)}^2$.

\begin{proposition}[A Sobolev sufficient condition]\label{prop:sobolev-to-barron}
If $D$ admits a bounded extension $H^s(D)\to H^s(\mathbb R^d)$ for $s>4+\frac{d}{2}$, then $\|v\|_{B^4(D)}\le C\|v\|_{H^s(D)}$. Thus $H^6$ suffices for both $d=2$ and $d=3$.
\end{proposition}
\begin{proof}
Multiply a bounded Sobolev extension by a fixed smooth compactly supported cutoff equal to one near $\overline D$, and denote the resulting integrable extension by $Ev$. Cauchy--Schwarz gives
\[
 \int(1+\|\omega\|_1)^4|\widehat{Ev}(\omega)|\,\dd\omega
 \le C\left(\int(1+|\omega|^2)^{-(s-4)}\,\dd\omega\right)^{1/2}
 \|Ev\|_{H^s(\mathbb R^d)}.
\]
The integral is finite for $s>4+\frac{d}{2}$.
\end{proof}

\begin{remark}\label{rem:sobolev-barron}
The Barron assumption is separate from the $H^2$ regularity needed for stability. High-order PDE regularity implies this sufficient Sobolev condition only on correspondingly smoother surfaces and charts; it is not a consequence of $C^3$ geometry alone.
\end{remark}

Let $\psi_{i,m}(\bxi)=\tanh(\omega_{i,m}\cdot\bxi+b_{i,m})$, where the parameters are i.i.d. with density $\pi_{i,q}$ on $Q_q=[-q,q]^2\times[-q,q]$, $q>0$.
\begin{assumption}[Admissible representation]\label{ass:admissible-density}
The density $\pi_{i,q}$ is positive almost everywhere on $Q_q$. Fix, independently of $q$, the coefficient $\alpha_i$ representing $u_i^\ast$ in \cite[Theorem~4.3]{HuWu2026}, and assume
\begin{align}
 I_{q,i}&:=\max_{|\gamma|\le2}\int_{Q_q}
 \frac{|\omega^\gamma\alpha_i(\omega,-b)|^2(1+\|\omega\|^2)}
 {\pi_{i,q}(\omega,b)}\,\dd\omega\,\dd b<\infty,
 \label{eq:Iqi}\\
 C_{q,i}&:=\operatorname*{ess\,sup}_{Q_q}
 \frac{(1+\|\omega\|)^2|\alpha_i(\omega,-b)|}
 {\pi_{i,q}(\omega,b)}<\infty.\label{eq:Cqi}
\end{align}
Bounds uniform in $q$ are additional assumptions.
\end{assumption}
Define the coefficient-bounded class
\begin{equation}\label{eq:weighted-rann-class}
 \mathcal V_{i,M_i,q,C_B}
 =\left\{\sum_m a_{i,m}\psi_{i,m}:
 \sum_m(1+\|\omega_{i,m}\|)^2|a_{i,m}|\le C_B\right\},
\end{equation}
Set $\mathcal V_{\bm M,q,C_B}=\prod_i\mathcal V_{i,M_i,q,C_B}$.
\begin{remark}\label{rem:Cq-role}
Taking $C_B\ge\max_i C_{q,i}$ places the Monte Carlo comparison network in this class almost surely. The radius is prescribed before collocation is drawn.
\end{remark}

\begin{lemma}[Derivative envelope]\label{lem:derivative-envelope}
Every $v_i\in\mathcal V_{i,M_i,q,C_B}$ satisfies $\|v_i\|_{C^2(\overline D_i)}\le CC_B$ and $\|v_i\|_{C^3(\overline D_i)}\le CqC_B$.
\end{lemma}
\begin{proof}
The bounded derivatives of $\tanh$ and the coefficient constraint give the stated bounds through order two. On a fixed bounded domain in $\mathbb R^d$, write $r=\|\omega\|\le\sqrt d\,q$ and $|x|\le R$. For every $q>0$,
\[
 \frac{r^k}{(1+r)^2}\le r\le\sqrt d\,q,
 \qquad k=1,2,3.
\]
Thus all derivatives of orders one through three are bounded by $CqC_B$. For the zeroth-order term, $|b|\le q$ and $|\tanh t|\le|t|$ give
\[
 |\tanh(\omega\cdot x+b)|\le Rr+|b|
 \le(\sqrt d\,R+1)q.
\]
Since $\sum_m|a_m|\le C_B$, this proves the full $C^3$ bound. The constants are independent of $q$ and width. The same argument applies to parameter patches ($d=2$) and the fixed ambient neighborhood ($d=3$).
\end{proof}
Since $u^\ast$ has zero mean,
\begin{equation}\label{eq:projection-C2}
 \|\Pi_0\bm v-\bm u^\ast\|_{\bm C^2}
 \le C_{\mathcal A}\|\bm v-\bm u^\ast\|_{\bm C^2}.
\end{equation}

\begin{theorem}[Patchwise $C^2$ approximation]\label{thm:atlas-C2-approx}
Assume $u^\ast\in\mathcal B_{\mathcal A}^4(\Gamma)$, Assumption~\ref{ass:admissible-density}, and $C_B\ge\max_iC_{q,i}$. Then
\begin{align}
 \mathbb E_\Theta\inf_{\bm v\in\mathcal V_{\bm M,q,C_B}}
 \|\bm v-\bm u^\ast\|_{\bm C^2}^2
 &\le C\sum_i\left(q^{-2}+\frac{I_{q,i}}{M_i}\right),\label{eq:atlas-C2-approx}\\
 \mathbb E_\Theta\inf_{\bm v\in\mathcal V_{\bm M,q,C_B}}
 \mathcal J_{\mathcal A}(\bm v)
 &\le C\sum_i\left(q^{-2}+\frac{I_{q,i}}{M_i}\right).\label{eq:atlas-loss-approx}
\end{align}
\end{theorem}
\begin{proof}
Fix a patch and suppress its index. Write $d=2$; the same construction applies in ambient dimension three. For $\theta_m=(\omega_m,b_m)\sim\pi_q$, set
\[
 \begin{gathered}
 A_\gamma(\theta)=\frac{\omega^\gamma\alpha(\omega,-b)}{\pi_q(\theta)},\\
 v_M(x)=\frac1M\sum_m A_0(\theta_m)\tanh(\omega_m\cdot x+b_m),
 \qquad T_q=\mathbb E_\Theta v_M.
 \end{gathered}
\]
The coefficient condition makes $v_M$ admissible. Set $S_\gamma=\|D^\gamma(v_M-T_q)\|_\infty$, $|\gamma|\le2$. The coefficient moment estimate in \cite[Eq.~(13)]{HuWu2026} gives, with $r=\|\omega\|$,
\[
 \int_{\mathbb R^{d+1}}r^k(r+|b|)|\alpha(\omega,-b)|
 \,\dd\omega\,\dd b\le C,\qquad k=0,1,2.
\]
Since $\mathbf1_{Q_q^c}\le\frac{r+|b|}{q}$ for every $q>0$, the differentiated integral representation yields
\[
 \|D^\gamma(u-T_q)\|_\infty
 \le\frac Cq\int_{\mathbb R^{d+1}}
 r^{|\gamma|}(r+|b|)|\alpha(\omega,-b)|\,\dd\omega\,\dd b
 \le Cq^{-1}.
\]
Consequently $\|u-T_q\|_{C^2}\le Cq^{-1}$ for all $q>0$. Lemma~4.6 of \cite{HuWu2026} gives $\mathbb E S_\gamma\le C\left(\frac{I_q}{M}\right)^{1/2}$. Constants may depend on the fixed domain and target, not on $q,M$. Replacing $\theta_m$ by an independent copy $\theta_m'$ changes $S_\gamma$ by at most $C M^{-1}(|A_\gamma(\theta_m)|+|A_\gamma(\theta_m')|)$. Since $\mathbb E|A_\gamma|^2\le I_q$, the Efron--Stein inequality (\cite[Proposition~1]{BoucheronBousquetLugosiMassart2005}) yields
\[
 \mathbb E S_\gamma^2
 =\operatorname{Var}(S_\gamma)+(\mathbb E S_\gamma)^2
 \le C\frac{I_q}{M}.
\]
Combining truncation and sampling, then summing over patches, proves \eqref{eq:atlas-C2-approx}. Finally, $\mathcal J_{\mathcal A}(\bm v) \le C\|\bm v-\bm u^\ast\|_{\bm C^2}^2$ because the exact solution satisfies the PDE and both transmission conditions and all differential coefficients are bounded.
\end{proof}

\section{Sampling error and quantitative convergence}\label{sec:sampling-analysis}
The stability estimate in Section~\ref{subsec:param-analysis} controls the solution error through the population loss. We now quantify the effect of finite collocation sampling and combine the resulting sampling bounds with the approximation estimates to obtain quantitative error bounds.
\subsection{A block least-squares oracle inequality}
The stability of least-squares approximation from random samples was studied by Cohen, Davenport, and Leviatan~\cite{CohenDavenportLeviatan2013}. Related fast generalization estimates for RaNN interface losses were established by Hu and Wu~\cite[Theorem~3.5 and Lemma~4.9]{HuWu2026}. Here we derive a block estimate for squared vector residuals from a relative Bernstein inequality under a deterministic covering-number bound. Condition on the auxiliary randomness defining the trial class $\mathcal V$, such as hidden features or reconstructed geometry. For $k=1,\ldots,K$, let $Z_{k,n}$, $n=1,\ldots,N_k$, be i.i.d. samples in $\mathcal Z_k$ with law $P_k$; different blocks may be dependent. For an integrable function $h$ on $\mathcal Z_k$, write
\[
 P_kh:=\int_{\mathcal Z_k}h(z)\,\dd P_k(z),
 \qquad
 P_{k,N_k}h:=N_k^{-1}\sum_{n=1}^{N_k}h(Z_{k,n}).
\]
For fixed $\lambda_k>0$ and vector residuals $R_{k,v}$, define
\[
 \mathcal J(v)=\sum_k\lambda_kP_k\|R_{k,v}\|_2^2,\qquad
 \widehat{\mathcal J}(v)=
 \sum_k\lambda_kP_{k,N_k}\|R_{k,v}\|_2^2.
\]
Here $K$ and the residual-vector dimensions are fixed.

\begin{proposition}[Block least-squares oracle inequality]
\label{thm:generic-localized-oracle}
Assume $\mathcal V\ne\emptyset$, $\mathcal R_k=\{R_{k,v}:v\in\mathcal V\}$ is pointwise measurable, and $\sup_{k,v}\|R_{k,v}\|_{\infty,2}\le B$ with $B\ge1$, where $\|R\|_{\infty,2}=\sup_z\|R(z)\|_2$. Suppose deterministic covering nets satisfy
\begin{equation}\label{eq:generic-cover}
 \log\mathcal N(\varepsilon,\mathcal R_k,\|\cdot\|_{\infty,2})
 \le m\log\left(1+\frac{A}{\varepsilon}\right),\qquad 0<\varepsilon\le B,
\end{equation}
where $m\ge1$, $A>0$. Let $N_{\min}=\min_kN_k$, $N_{\max}=\max_kN_k$, and let a measurable $\widehat v\in\mathcal V$ satisfy $\widehat{\mathcal J}(\widehat v) \le\inf_{\mathcal V}\widehat{\mathcal J}+\varepsilon_{\rm opt}$ with a nonnegative measurable gap. For $0<\delta<1$, with conditional probability at least $1-\delta$,
\begin{equation}\label{eq:generic-oracle-main}
 \mathcal J(\widehat v)\le C\left[
 \inf_{\mathcal V}\mathcal J+\varepsilon_{\rm opt}
 +\frac{B^2}{N_{\min}}
 \left\{m\log(\mathrm e+2AN_{\max})+\log\left(\frac{1}{\delta}\right)\right\}\right].
\end{equation}
Moreover,
\begin{equation}\label{eq:generic-oracle-expectation}
 \mathbb E_{\mathsf X}\mathcal J(\widehat v)\le C\left[
 \inf_{\mathcal V}\mathcal J+\mathbb E_{\mathsf X}\varepsilon_{\rm opt}
 +\frac{B^2m\log(\mathrm e+2AN_{\max})}{N_{\min}}\right].
\end{equation}
The constant depends only on the fixed blocks and weights.
\end{proposition}
\begin{proof}
For $\ell_R=\|R\|_2^2$, $0\le\ell_R\le B^2$ and $\operatorname{Var}_{P_k}(\ell_R)\le B^2P_k\ell_R$. Choose $\varepsilon=\frac{B}{N_{\max}}$ and deterministic $\varepsilon$-nets $\mathcal G_k\subset\mathcal R_k$ with $\log|\mathcal G_k|\le m\log(\mathrm e+2AN_{\max})$, recentring an $\frac{\varepsilon}{2}$-cover if necessary. Bernstein's inequality (\cite[Section~2.8]{BoucheronLugosiMassart2013}) and Young's inequality give
\[
 |(P_{k,N_k}-P_k)\ell_G|
 \le \sqrt{\frac{2B^2(P_k\ell_G)t}{N_k}}+\frac{2B^2t}{3N_k}
 \le\frac{1}{4}P_k\ell_G+\frac{CB^2t}{N_k}
\]
with probability at least $1-2e^{-t}$. A union bound with $t=m\log(\mathrm e+2AN_{\max})+\log\left(\frac{2K}{\delta}\right)$ makes this simultaneous over all nets and blocks. For $\|R-G\|_{\infty,2}\le\varepsilon$, $\|\ell_R-\ell_G\|_\infty\le2B\varepsilon$; the resulting errors are bounded by $\frac{CB^2}{N_k}$. Hence, simultaneously for all $v\in\mathcal V$,
\begin{equation}\label{eq:relative-bernstein-main}
 |\widehat{\mathcal J}(v)-\mathcal J(v)|
 \le\frac{1}{4}\mathcal J(v)+\Delta_N,\qquad
 \Delta_N=\frac{CB^2t}{N_{\min}}.
\end{equation}
For any $v_\circ\in\mathcal V$, empirical near-minimality gives $\frac{3}{4}\mathcal J(\widehat v) \le\frac{5}{4}\mathcal J(v_\circ)+\varepsilon_{\rm opt}+2\Delta_N$. Taking the infimum proves \eqref{eq:generic-oracle-main}. Finally, the positive part of $\frac{3}{4}\mathcal J(\widehat v) -\frac{5}{4}\inf_{\mathcal V}\mathcal J-\varepsilon_{\rm opt}$ has the exponential tail obtained by setting $\delta=e^{-s}$. Integrating that tail proves \eqref{eq:generic-oracle-expectation}. Only within-block independence was used.
\end{proof}

\subsection{Patchwise end-to-end error}
Write $M_\Sigma=\sum_iM_i$ and let $N_{\min},N_{\max}$ range over all patch and interface sample sizes. For the following sampling bounds assume $u_i^\ast\in C^2(\overline D_i)$ and $\tilde f_i\in L^\infty(D_i)$, and set
\begin{equation}\label{eq:Bres}
 B_{\rm res}=C_{\mathcal A,\eta}
 \left(1+C_B+\max_i\|u_i^\ast\|_{C^2}
              +\max_i\|\tilde f_i\|_\infty\right)\ge1.
\end{equation}
\begin{lemma}[Residual envelope and entropy]\label{lem:atlas-covering}
Conditioned on the features, every residual block has envelope $B_{\rm res}$ and
\begin{equation}\label{eq:res-covering}
 \log\mathcal N(\varepsilon,\mathcal R_k,\|\cdot\|_{\infty,2})
 \le M_\Sigma\log\left(1+\frac{CC_B}{\varepsilon}\right)
 \le M_\Sigma\log\left(1+\frac{CB_{\rm res}}{\varepsilon}\right).
\end{equation}
\end{lemma}
\begin{proof}
Rescale $c_{i,m}=(1+\|\omega_{i,m}\|)^2a_{i,m}$. The admissible set $K=\prod_i\{c_i:\|c_i\|_1\le C_B\}$ lies in an $\ell^1$ ball of radius $JC_B$. Bounded differential coefficients imply $\|R_k(c)-R_k(c')\|_{\infty,2}\le C\|c-c'\|_1$, independently of bandwidth and width. A volumetric $\frac{\varepsilon}{C}$-net of $K$, with centers in $K$, has at most $\left(1+\frac{CC_B}{\varepsilon}\right)^{M_\Sigma}$ elements. Its image gives the required deterministic residual net. The envelope follows from Lemma~\ref{lem:derivative-envelope}.
\end{proof}

Let $\widehat{\bm v}\in\mathcal V_{\bm M,q,C_B}$ be measurable, put $\widehat{\bm u}=\Pi_0\widehat{\bm v}$, and define
\begin{equation}\label{eq:atlas-opt-gap}
 \varepsilon_{\rm opt}
 =\widehat{\mathcal J}_{\mathcal A}(\widehat{\bm v})
 -\inf_{\mathcal V_{\bm M,q,C_B}}
       \widehat{\mathcal J}_{\mathcal A}\ge0,\qquad
 L_N=\log(\mathrm e+CB_{\rm res}N_{\max}).
\end{equation}
\begin{theorem}[RaNN generalization]\label{thm:statA-atlas}
For fixed features, with probability at least $1-\delta$,
\begin{equation}\label{eq:localized-generalization-atlas}
 \mathcal J_{\mathcal A}(\widehat{\bm v})
 \le C\left[
 \inf_{\mathcal V_{\bm M,q,C_B}}\|\bm v-\bm u^\ast\|_{\bm C^2}^2
 +\varepsilon_{\rm opt}
 +\frac{B_{\rm res}^2}{N_{\min}}
 \{M_\Sigma L_N+\log\left(\frac{1}{\delta}\right)\}\right].
\end{equation}
Also,
\begin{equation}\label{eq:localized-generalization-expectation}
 \mathbb E_{\mathsf X}\mathcal J_{\mathcal A}(\widehat{\bm v})
 \le C\left[
 \inf_{\mathcal V_{\bm M,q,C_B}}\|\bm v-\bm u^\ast\|_{\bm C^2}^2
 +\mathbb E_{\mathsf X}\varepsilon_{\rm opt}
 +\frac{B_{\rm res}^2M_\Sigma L_N}{N_{\min}}\right].
\end{equation}
\end{theorem}
\begin{proof}
Apply Proposition~\ref{thm:generic-localized-oracle} and Lemma~\ref{lem:atlas-covering}, using $\mathcal J_{\mathcal A}(\bm v) \le C\|\bm v-\bm u^\ast\|_{\bm C^2}^2$.
\end{proof}

\begin{theorem}[Quantitative patchwise error]\label{thm:convA-atlas}
Under the hypotheses of Theorem~\ref{thm:atlas-C2-approx},
\begin{equation}\label{eq:atlas-end-to-end}
 \mathbb E_{\Theta,\mathsf X}
 \|\widehat{\bm u}-\bm u^\ast\|_{0,\mathcal A}^2
 \le C\left[
 \sum_i\left(q^{-2}+\frac{I_{q,i}}{M_i}\right)
 +\frac{B_{\rm res}^2M_\Sigma L_N}{N_{\min}}
 +\mathbb E_{\Theta,\mathsf X}\varepsilon_{\rm opt}\right].
\end{equation}
No discrete trace-inverse constant occurs.
\end{theorem}
\begin{proof}
Combine Corollary~\ref{cor:atlas-residual-L2} with the conditional expectation bound above, then average over the features and apply Theorem~\ref{thm:atlas-C2-approx}.
\end{proof}

\begin{corollary}[Growth-aware and favorable rates]\label{cor:balanced-rate}
Assume $M_i\asymp M$, $N_i,N_e\asymp N$, $\widehat{\bm v}\in\mathcal V_{\bm M,q,C_B}$ with $\varepsilon_{\rm opt}=0$, and $\max_iI_{q,i}\le C(1+q^{\kappa_I})$, $\max_iC_{q,i}\le C(1+q^{\kappa_C})$ for $\kappa_I,\kappa_C\ge0$. Choose $C_B\asymp1+q^{\kappa_C}$ large enough for admissibility. Then
\begin{equation}\label{eq:growth-aware-rate}
 \mathbb E\|\widehat{\bm u}-\bm u^\ast\|_{0,\mathcal A}^2
 \le C\left[q^{-2}+\frac{1+q^{\kappa_I}}M
 +\frac{(1+q^{2\kappa_C})M}N
 \log\!\big(\mathrm e+C(1+q^{\kappa_C})N\big)\right].
\end{equation}
If $\kappa_I=\kappa_C=0$, taking $q\asymp M^{1/2}$ gives
\begin{equation}\label{eq:balanced-rate}
 \mathbb E\|\widehat{\bm u}-\bm u^\ast\|_{0,\mathcal A}^2
 \le C\left(M^{-1}+\frac{M\log(\mathrm e N)}N\right).
\end{equation}
Choosing $M$ of order $\left[\frac{N}{\log(\mathrm e N)}\right]^{1/2}$ balances the terms, giving squared error of order $\left[\frac{\log(\mathrm e N)}{N}\right]^{1/2}$.
\end{corollary}
\begin{proof}
Insert the assumed growth and $B_{\rm res}^2\le C(1+q^{2\kappa_C})$ into \eqref{eq:atlas-end-to-end}.
\end{proof}
Uniform representation bounds are additional assumptions; they are not established for the practical target-independent initialization used below.

\subsection{Applicability and elliptic extensions}\label{subsec:computed-solutions}
The statistical estimates apply to estimators in a prescribed coefficient class, with their empirical excess loss retained. The following corollary and remark specify this applicability for computed solutions. We then extend the analysis to symmetric elliptic surface operators.
\begin{corollary}[Admissibility of computed solutions]
\label{cor:unconstrained-admissible}
Fix the features and a deterministic radius $C_B$ before collocation is drawn. Let $\widehat{\bm a}^{\,\rm LS}$ be a measurable choice of coefficients attaining the empirical minimum over the full fixed-feature span, and let $\widehat{\bm v}^{\,\rm LS}$ be its network. Define
\[
 C_{{\rm emp},i}
 =\sum_m(1+\|\omega_{i,m}\|)^2|\widehat a_{i,m}^{\,\rm LS}|,\qquad
 \mathcal E_{\rm adm}=\{\max_iC_{{\rm emp},i}\le C_B\}.
\]
On $\mathcal E_{\rm adm}$ the network belongs to $\mathcal V_{\bm M,q,C_B}$, attains the minimum over this class, and has zero optimization gap, so Theorem~\ref{thm:statA-atlas} holds on the intersection with its sampling event. Under the hypotheses of Theorem~\ref{thm:convA-atlas},
\[
 \mathbb E_{\Theta,\mathsf X}\!\left[
 \mathbf1_{\mathcal E_{\rm adm}}
 \|\Pi_0\widehat{\bm v}^{\,\rm LS}-\bm u^\ast\|_{0,\mathcal A}^2
 \right]
 \le C\left[\sum_i\left(q^{-2}+\frac{I_{q,i}}{M_i}\right)
 +\frac{B_{\rm res}^2M_\Sigma L_N}{N_{\min}}\right].
\]
\end{corollary}
\begin{proof}
A full-span minimizer satisfying the coefficient condition also minimizes the loss over the prescribed class. Select a constrained minimizer that agrees with it on $\mathcal E_{\rm adm}$ and apply Theorem~\ref{thm:convA-atlas}.
\end{proof}
\begin{remark}[Scope of the statistical estimates]\label{rem:Cemp-diagnostic}
The observed $C_{\rm emp}$ cannot replace the preassigned $C_B$ in a fixed-class estimate. No lower bound on $\mathbb P(\mathcal E_{\rm adm})$ or unconditional statistical error bound is asserted. Approximate solutions satisfying the coefficient condition retain their gap $\varepsilon_{\rm opt}$ relative to the same class. Deterministic residual stability applies independently of these statistical conditions.
\end{remark}

\begin{corollary}[Symmetric elliptic operators]\label{cor:general-elliptic}
Let $\mathcal Lu=-\nabla_\Gamma\cdot(A\nabla_\Gamma u)+cu$, where $A$ is a sufficiently smooth symmetric, uniformly positive tangential tensor and $c\ge0$ is sufficiently smooth. Assume coercivity, or work on the kernel-orthogonal subspace, and assume global $H^2$ dual regularity. Replacing $\mathcal G_i$ by the chart form of $\mathcal L$ and $\delta_e^\mu$ by the flux jump
\[
 \delta_e^A(\bm v)=
 (A\nabla_\Gamma v_i)\cdot\mu_{i,e}
 +(A\nabla_\Gamma v_j)\cdot\mu_{j,e}
\]
gives the analogues of Theorems~\ref{thm:atlas-L2-stability} and~\ref{thm:convA-atlas}. Postprocessing is the identity in the coercive case and the kernel-orthogonal projection otherwise.
\end{corollary}
\begin{proof}
Symmetry pairs the value jump with the dual flux in Green's identity. The assumed dual regularity yields the same trace bounds; approximation and sampling use fixed linear differential operators of orders at most two. In particular this covers $\mathcal L=-\Delta_\Gamma+c$ with constant $c>0$.
\end{proof}

\section{Embedded approximation and geometric consistency}\label{sec:geometry}
We next use a single ambient trial space. Perturbations of locations, normals, and curvature affect its differential operator; a reconstructed surface additionally changes the measure used for collocation.

\subsection{Exact geometry and ambient approximation}
Retain the closed, connected $C^3$ surface $\Gamma$ and the mean-zero Poisson problem. On a fixed tubular neighborhood $\Omega_\delta=\{X:\operatorname{dist}(X,\Gamma)<\delta\}$, assume an extension $U^\ast\in B^4(\Omega_\delta)$ with $U^\ast|_\Gamma=u^\ast$. This is an ambient, three-dimensional Barron assumption, imposed independently of the patchwise regularity used earlier.

For $q>0$, draw $\Theta=\{(\omega_m,b_m)\}_{m=1}^M$ independently from a density $\pi_q^{\rm ext}$ supported on $Q_q^{(3)}=[-q,q]^3\times[-q,q]$ and positive almost everywhere there. Fix the differentiated $\tanh$ representation of $U^\ast$ independently of $q$, and assume
\begin{align}
 I_q^{\rm ext}
 &:=\max_{|\gamma|\le2}\int_{Q_q^{(3)}}
 \frac{|\omega^\gamma\alpha^{\rm ext}(\omega,-b)|^2(1+\|\omega\|^2)}
 {\pi_q^{\rm ext}(\omega,b)}\,\dd\omega\,\dd b<\infty,
 \label{eq:Iq-ext}\\
 C_q^{\rm ext}
 &:=\operatorname*{ess\,sup}_{Q_q^{(3)}}
 \frac{(1+\|\omega\|)^2|\alpha^{\rm ext}(\omega,-b)|}
 {\pi_q^{\rm ext}(\omega,b)}<\infty.
 \label{eq:Cq-ext}
\end{align}
With a deterministic radius $C_B\ge C_q^{\rm ext}$, use
\begin{equation}\label{eq:rann-ambient}
 \mathcal V^{\rm ext}_{M,q,C_B}
 :=\left\{U(X)=\sum_{m=1}^Ma_m\tanh(\omega_m\cdot X+b_m):
 \sum_m(1+\|\omega_m\|)^2|a_m|\le C_B\right\}.
\end{equation}
Write $\mu_\Gamma=|\Gamma|^{-1}\dd s$ and draw $\mathsf X=(X_1,\ldots,X_N)$ independently from $\mu_\Gamma$, independently of $\Theta$. Define $\mathscr R_\Gamma(U)=-\Delta_\Gamma(U|_\Gamma)-f$ and
\begin{align}
 \mathcal J_\Gamma(U)&=\|\mathscr R_\Gamma(U)\|_{L^2(\Gamma)}^2,
 \label{eq:J-global}\\
 \widehat{\mathcal J}_\Gamma(U)
 &=\frac{|\Gamma|}{N}\sum_{n=1}^N|\mathscr R_\Gamma(U)(X_n)|^2.
 \label{eq:Jhat-global}
\end{align}
For a measurable estimator $\widehat U_M\in\mathcal V^{\rm ext}_{M,q,C_B}$, define
\begin{equation}\label{eq:opt-global}
 \varepsilon_{\rm opt}^\Gamma
 :=\widehat{\mathcal J}_\Gamma(\widehat U_M)
 -\inf_{V\in\mathcal V^{\rm ext}_{M,q,C_B}}
 \widehat{\mathcal J}_\Gamma(V)\ge0,
 \qquad \widehat u_M=\Pi_0^\Gamma(\widehat U_M|_\Gamma).
\end{equation}

\begin{theorem}[Global embedded $H^2$ estimate]\label{thm:global-H2-rate}
Under the preceding assumptions, with $B_\Gamma=C_\Gamma(1+C_B+\|f\|_{L^\infty(\Gamma)})\ge1$,
\begin{equation}\label{eq:global-H2-rate}
 \mathbb E_{\Theta,\mathsf X}\|\widehat u_M-u^\ast\|_{H^2(\Gamma)}^2
 \le C\left[q^{-2}+\frac{I_q^{\rm ext}}{M}
 +\frac{B_\Gamma^2M\log(\mathrm e+CB_\Gamma N)}{N}
 +\mathbb E_{\Theta,\mathsf X}\varepsilon_{\rm opt}^\Gamma\right].
\end{equation}
\end{theorem}
\begin{proof}
The ambient construction of Theorem~\ref{thm:atlas-C2-approx} supplies an admissible comparison network with expected squared $C^2(\Omega_\delta)$ error at most $C\left(q^{-2}+\frac{I_q^{\rm ext}}{M}\right)$. The exact surface operator is bounded from ambient $C^2$ to $L^2(\Gamma)$. The derivative envelope bounds all residuals by $B_\Gamma$; covering the rescaled coefficient ball gives
\[
 \log\mathcal N(\varepsilon,\mathscr R_\Gamma(
 \mathcal V^{\rm ext}_{M,q,C_B}),\|\cdot\|_\infty)
 \le CM\log\left(1+\frac{CB_\Gamma}{\varepsilon}\right),
 \qquad 0<\varepsilon\le B_\Gamma.
\]
Proposition~\ref{thm:generic-localized-oracle}, conditional on $\Theta$ with block $(\mu_\Gamma,|\Gamma|)$, therefore bounds $\mathbb E\mathcal J_\Gamma(\widehat U_M)$ by the right-hand side of \eqref{eq:global-H2-rate}. Finally, the mean-zero error satisfies
\[
 \|\widehat u_M-u^\ast\|_{H^2(\Gamma)}
 \le C\|\Delta_\Gamma(\widehat u_M-u^\ast)\|_{L^2(\Gamma)}
 =C\mathcal J_\Gamma(\widehat U_M)^{1/2}.
\]
This uses global smoothness on $\Gamma$, not a broken-$H^2$ estimate for independently randomized patches.
\end{proof}

\paragraph{Exact level sets}
For a compact regular level set $\Gamma=\{\phi=0\}\Subset\Omega$, with $\phi\in C^3(\Omega)$ and $|\nabla\phi|>0$ near $\Gamma$, put $n=\frac{\nabla\phi}{|\nabla\phi|}$, $P=I-nn^\top$, and $H=\frac{1}{2}\operatorname{div}n$. For any $C^2$ ambient extension $U$,
\begin{align}
 \nabla_\Gamma(U|_\Gamma)&=P\nabla U,\label{eq:ls-grad}\\
 \Delta_\Gamma(U|_\Gamma)
 &=P:D^2U-2Hn\cdot\nabla U
 =\Delta U-n^\top D^2U\,n-2Hn\cdot\nabla U.
 \label{eq:ls-lb}
\end{align}
Here $A:B=\operatorname{tr}(A^\top B)$. These exact identities are extension independent (\cite{Goldman2005Curvature,Dziuk2013fem}), so exact level-set geometry introduces no additional consistency error or constant-normal constraint. The theorem also covers independent samples from a law $\nu=\rho\mu_\Gamma$, independent of $\Theta$, with $0<\rho_-\le\rho\le\rho_+<\infty$: use empirical weights $\frac{1}{\rho}$ and apply the oracle inequality to $\frac{\mathscr R_\Gamma}{\sqrt\rho}$.

\subsection{Consistency of geometric data and surface measure}
Let $F_h(X)$ be the computational location corresponding to $X\in\Gamma$, with supplied unit normal $n_h$ and mean curvature $H_h$. These fields may come from a level set, a reconstructed surface, or local point-cloud fitting~(\cite{Cazals2005fitting,Walker2015fs}); no rate for a particular reconstruction algorithm is assumed. Fix $f^e\in W^{1,\infty}(\Omega_\delta)$ with trace $f$, independently of $h$, using its locally Lipschitz representative. Assume measurable inputs satisfying
\begin{equation}\label{eq:pc-geom-assumptions}
 \|F_h-\operatorname{id}_\Gamma\|_\infty\le\varepsilon_X\le\frac{\delta}{2},
 \quad \|n_h\circ F_h-n\|_\infty\le\varepsilon_n,
 \quad \|H_h\circ F_h-H\|_\infty\le\varepsilon_H,
 \quad |n_h|=1.
\end{equation}
The location mismatch can include tangential displacement. Segments joining $X$ to $F_h(X)$ remain in $\Omega_\delta$, where all ambient norms below are taken. Define
\[
 \Delta_{\Gamma,h}U
 :=\Delta U-n_h^\top D^2U\,n_h-2H_hn_h\cdot\nabla U.
\]
It is a genuine surface Laplacian only when the supplied fields are the normal and signed mean curvature of that surface.

\begin{proposition}[Geometric operator perturbation]\label{prop:pointcloud-geometry}
For $U\in C^3(\Omega_\delta)$ with finite indicated norms,
\begin{equation}\label{eq:pointcloud-operator-perturb}
 \|(\Delta_{\Gamma,h}U)\circ F_h-\Delta_\Gamma(U|_\Gamma)\|_\infty
 \le C\bigl[(\varepsilon_n+\varepsilon_H)\|U\|_{C^2}
                 +\varepsilon_X\|U\|_{C^3}\bigr],
\end{equation}
and $\|f^e\circ F_h-f\|_\infty \le C\varepsilon_X\|f^e\|_{W^{1,\infty}}$. On $\mathcal V^{\rm ext}_{M,q,C_B}$, the squared $L^2(\Gamma)$ residual difference is at most $CE_{\rm geo}$, where
\begin{equation}\label{eq:Egeo-pointcloud}
 E_{\rm geo}:=C_B^2(\varepsilon_n+\varepsilon_H)^2
 +q^2C_B^2\varepsilon_X^2
 +\varepsilon_X^2\|f^e\|_{W^{1,\infty}}^2.
\end{equation}
\end{proposition}
\begin{proof}
Write $Y=F_h(X)$, $P=I-n(X)n(X)^\top$ and $P_h=I-n_h(Y)n_h(Y)^\top$. Then $\|P_h-P\|\le2\varepsilon_n$ and $|H_h(Y)n_h(Y)-H(X)n(X)| \le\varepsilon_H+\|H\|_\infty\varepsilon_n$. Subtraction gives
\begin{align*}
 &(\Delta_{\Gamma,h}U)(Y)-\Delta_\Gamma(U|_\Gamma)(X)\\
 &=(P_h-P):D^2U(Y)
 -2(H_h(Y)n_h(Y)-H(X)n(X))\cdot\nabla U(Y)\\
 &\quad+P:(D^2U(Y)-D^2U(X))
 -2H(X)n(X)\cdot(\nabla U(Y)-\nabla U(X)).
\end{align*}
The mean-value theorem controls the last two terms and the forcing difference. The derivative envelope gives $\|U\|_{C^2}\le CC_B$ and $\|U\|_{C^3}\le CqC_B$. Squaring and integrating proves the residual bound.
\end{proof}

Define the pullback residual and its loss using exact area:
\begin{equation}\label{eq:pullback-residual-loss}
 \mathscr R_h(U):=(-\Delta_{\Gamma,h}U-f^e)\circ F_h,
 \qquad \mathcal J_h(U)=\|\mathscr R_h(U)\|_{L^2(\Gamma)}^2.
\end{equation}
For an individual smooth network, set $D_h(U)=\|\mathscr R_h(U)-\mathscr R_\Gamma(U)\|_{L^2(\Gamma)}$. The triangle inequality and exact-surface elliptic stability give
\begin{equation}\label{eq:actual-network-defect}
 \mathcal J_\Gamma(U)\le2\mathcal J_h(U)+2D_h(U)^2,
 \qquad
 \|\Pi_0^\Gamma(U|_\Gamma)-u^\ast\|_{H^2(\Gamma)}^2
 \le C[\mathcal J_h(U)+D_h(U)^2].
\end{equation}
These comparisons require no coefficient bound, but the defect must be evaluated on the same network whose error is assessed. On the prescribed class, the proposition yields the two-sided comparison
\begin{equation}\label{eq:two-way-pullback-loss}
 \mathcal J_\Gamma(U)\le2\mathcal J_h(U)+CE_{\rm geo},
 \qquad \mathcal J_h(U)\le2\mathcal J_\Gamma(U)+CE_{\rm geo}.
\end{equation}

\begin{assumption}[Reconstructed surface and area distortion]\label{ass:surface-jacobian}
In addition to \eqref{eq:pc-geom-assumptions}, let $F_h$ be a $C^1$ diffeomorphism from $\Gamma$ onto a closed surface $\Gamma_h\subset\Omega_\delta$. In an orthonormal basis of $T_X\Gamma$, set
\begin{align}
 J_{F_h}(X)&=\det\bigl((D_\Gamma F_h)^\top D_\Gamma F_h\bigr)^{1/2},
 \label{eq:surface-jacobian}\\
 \|J_{F_h}-1\|_\infty&\le\varepsilon_J\le\varepsilon_J^0<1,
 \label{eq:surface-jacobian-error}
\end{align}
where $\varepsilon_J^0$ is fixed. The supplied $n_h,H_h$ need not be geometric fields of $\Gamma_h$; interpreting them as such requires additional regularity, for example a uniformly regular $C^2$ reconstruction.
\end{assumption}
The correspondence is needed only for analysis. Its Jacobian bound is additional: small location error alone permits rapidly oscillating maps and does not control area distortion.

\begin{proposition}[Surface measure and sampling laws]\label{prop:surface-measure-consistency}
Under Assumption~\ref{ass:surface-jacobian}, for $g\in L^2(\Gamma_h)$,
\begin{align}
 \|g\|_{L^2(\Gamma_h)}^2
 &=\int_\Gamma|g\circ F_h|^2J_{F_h}\,\dd s,
 \label{eq:surface-change-vars}\\
 (1-\varepsilon_J)\|g\circ F_h\|_{L^2(\Gamma)}^2
 &\le\|g\|_{L^2(\Gamma_h)}^2
 \le(1+\varepsilon_J)\|g\circ F_h\|_{L^2(\Gamma)}^2.
 \label{eq:surface-L2-equivalence}
\end{align}
In particular,
\begin{equation}\label{eq:area-equivalence}
 (1-\varepsilon_J)|\Gamma|\le|\Gamma_h|\le(1+\varepsilon_J)|\Gamma|.
\end{equation}
For normalized area $\mu_{\Gamma_h}=|\Gamma_h|^{-1}\dd s_h$, put $\rho_h=\frac{\dd(F_{h\#}\mu_\Gamma)}{\dd\mu_{\Gamma_h}}$. Then
\begin{align}
 \rho_h(F_h(X))&=\frac{|\Gamma_h|}{|\Gamma|J_{F_h}(X)},
 \label{eq:pushforward-density}\\
 \frac{1-\varepsilon_J}{1+\varepsilon_J}
 &\le\rho_h\le\frac{1+\varepsilon_J}{1-\varepsilon_J},
 \qquad \|\rho_h-1\|_\infty\le\frac{2\varepsilon_J}{1-\varepsilon_J}.
 \label{eq:pushforward-density-bounds}
\end{align}
\end{proposition}
\begin{proof}
The area formula proves the first identity; bounding $J_{F_h}$ gives the norm bounds and, with $g=1$, the area bounds. Applying the same formula to normalized measures gives $\rho_h$. Finally, $\left|\frac{|\Gamma_h|}{|\Gamma|}-J_{F_h}\right|\le2\varepsilon_J$ gives the last bound.
\end{proof}
Thus transported true-area samples and direct reconstructed-area samples generally have different laws; convergence of $\rho_h$ to one does not identify their finite-sample estimators.

Writing $\mathscr R_h^\sharp(U)=-\Delta_{\Gamma,h}U-f^e$ on $\Gamma_h$, set
\begin{equation}\label{eq:J-surface-reconstructed}
 \mathcal J_h^\sharp(U)=\|\mathscr R_h^\sharp(U)\|_{L^2(\Gamma_h)}^2.
\end{equation}
The preceding results imply
\begin{align}
 (1-\varepsilon_J)\mathcal J_h(U)
 &\le\mathcal J_h^\sharp(U)\le(1+\varepsilon_J)\mathcal J_h(U),
 \label{eq:J-pullback-surface-equivalence}\\
 \mathcal J_\Gamma(U)&\le\frac{2}{1-\varepsilon_J}\mathcal J_h^\sharp(U)+CE_{\rm geo},
 \nonumber\\
 \mathcal J_h^\sharp(U)&\le2(1+\varepsilon_J)\mathcal J_\Gamma(U)+CE_{\rm geo}.
 \label{eq:operator-measure-Strang}
\end{align}
Area distortion changes equivalence constants; the additive term comes from operator and data perturbations. A pointwise zero residual has zero loss under either measure.

\subsection{End-to-end estimates and geometry accuracy}
Let $\mathscr G_h=(F_h,n_h,H_h)$ be deterministic or reconstructed from geometry data, independently of $\Theta$. Conditional on $(\mathscr G_h,\Theta)$, the two sampling schemes use
\begin{equation}\label{eq:direct-surface-sampling-law}
 X_n\stackrel{\rm i.i.d.}{\sim}\mu_\Gamma
 \quad\hbox{or}\quad
 Y_n\stackrel{\rm i.i.d.}{\sim}\mu_{\Gamma_h},
\end{equation}
respectively, with empirical losses
\begin{align}
 \widehat{\mathcal J}_h(U)
 &=\frac{|\Gamma|}{N}\sum_{n=1}^N|\mathscr R_h(U)(X_n)|^2,
 \label{eq:Jhat-pc}\\
 \widehat{\mathcal J}_h^\sharp(U)
 &=\frac{|\Gamma_h|}{N}\sum_{n=1}^N|\mathscr R_h^\sharp(U)(Y_n)|^2.
 \label{eq:Jhat-surface-reconstructed}
\end{align}
The second scheme requires Assumption~\ref{ass:surface-jacobian}. For measurable estimators $\widehat U_{M,h},\widehat U_{M,h}^\sharp$ in $\mathcal V^{\rm ext}_{M,q,C_B}$, define their gaps relative to this class:
\begin{align}
 \varepsilon_{\rm opt}^h
 &=\widehat{\mathcal J}_h(\widehat U_{M,h})-\inf_U\widehat{\mathcal J}_h(U),
 \label{eq:opt-pc}\\
 \varepsilon_{\rm opt}^{h,\sharp}
 &=\widehat{\mathcal J}_h^\sharp(\widehat U_{M,h}^\sharp)
 -\inf_U\widehat{\mathcal J}_h^\sharp(U).
 \label{eq:opt-surface-reconstructed}
\end{align}
A split between geometry data and PDE collocation data, with independent hidden features, implements the stated conditional sampling laws when PDE points follow the prescribed area law. Reusing the reconstruction points for collocation is not covered. Estimates may be averaged over random geometry if the tolerances and constants hold almost surely with deterministic bounds.

\begin{lemma}[Uniform residual envelopes and covering]\label{prop:pc-uniform-stat}
Under \eqref{eq:pc-geom-assumptions}, assume $\varepsilon_H\le\varepsilon_0$ with fixed $\varepsilon_0$. For every admissible geometry and feature realization, $\|\mathscr R_h(U)\|_\infty\le B_\ast$ uniformly on the prescribed class, where $B_\ast=C(1+C_B+\|f^e\|_\infty)\ge1$, and
\begin{equation}\label{eq:pc-Linf-cover}
 \log\mathcal N\bigl(\varepsilon,
 \mathscr R_h(\mathcal V^{\rm ext}_{M,q,C_B}),\|\cdot\|_\infty\bigr)
 \le CM\log\left(1+\frac{CB_\ast}{\varepsilon}\right),\qquad0<\varepsilon\le B_\ast.
\end{equation}
Under Assumption~\ref{ass:surface-jacobian}, the same assertions hold for $\mathscr R_h^\sharp$ on $\Gamma_h$. Constants are independent of $h,M,N,q$.
\end{lemma}
\begin{proof}
The bounds $|n_h|=1$ and $\|H_h\circ F_h\|_\infty \le\|H\|_\infty+\varepsilon_0$ give the envelope. Linearity gives $\|\mathscr R_h(U_a)-\mathscr R_h(U_{a'})\|_\infty \le C\sum_m(1+\|\omega_m\|)^2|a_m-a_m'|$. Cover the rescaled $\ell^1$ ball as in Lemma~\ref{lem:atlas-covering}. For measurable fields, work on a fixed full-measure set independent of the coefficients. Coefficient continuity gives a pointwise measurable class. In the direct scheme, use the bijection $F_h$.
\end{proof}

Choose a deterministic $h$-uniform envelope $B\ge B_\ast$ and set
\begin{equation}\label{eq:geometry-general-budget}
 \mathfrak R_{M,N,q}:=q^{-2}+\frac{I_q^{\rm ext}}{M}
 +\frac{B^2M\log(\mathrm e+CBN)}{N}+\eta_{\rm opt}.
\end{equation}
\begin{theorem}[Reconstructed-geometry error]\label{thm:pointcloud-strang}\label{thm:surface-direct-strang}
Assume the ambient approximation and coefficient hypotheses of Theorem~\ref{thm:global-H2-rate}, the hypotheses of Proposition~\ref{prop:pointcloud-geometry} and Lemma~\ref{prop:pc-uniform-stat}, and the respective sampling law above, with $\Theta$ independent of $\mathscr G_h$. Let $\widehat U$ be either estimator, with $\mathbb E[\varepsilon_{\rm opt}\mid\mathscr G_h]\le\eta_{\rm opt}$, where the expectation includes features and collocation points. Then, conditional on any admissible reconstruction,
\begin{equation}\label{eq:pointcloud-strang}
 \mathbb E\!\left[
 \|\Pi_0^\Gamma(\widehat U|_\Gamma)-u^\ast\|_{H^2(\Gamma)}^2
 \mid\mathscr G_h\right]
 \le C[\mathfrak R_{M,N,q}+E_{\rm geo}].
\end{equation}
The constant is independent of $h,M,N,q$; in the direct-area case it may depend on $\varepsilon_J^0$. For $F_h=\operatorname{id}_\Gamma$, $E_{\rm geo}=C_B^2(\varepsilon_n+\varepsilon_H)^2$.
\end{theorem}
\begin{proof}
Denote the selected population loss by $\mathcal J_h^\circ$. Equations~\eqref{eq:two-way-pullback-loss} and \eqref{eq:operator-measure-Strang} give $\mathcal J_\Gamma\le C\mathcal J_h^\circ+CE_{\rm geo}$ and $\mathcal J_h^\circ\le C\mathcal J_\Gamma+CE_{\rm geo}$ on the class. Conditional on $(\mathscr G_h,\Theta)$, apply Proposition~\ref{thm:generic-localized-oracle} with the preceding lemma and block $(\mu_\Gamma,|\Gamma|)$ or $(\mu_{\Gamma_h},|\Gamma_h|)$. The area bounds keep the latter weight uniform. Apply the first loss comparison to $\widehat U$ and the second to an admissible ambient comparison network. Independence leaves the conditional feature law unchanged, so averaging over $\Theta$ gives the approximation term $C\left(q^{-2}+\frac{I_q^{\rm ext}}{M}\right)$. Exact-surface elliptic stability completes the proof.
\end{proof}

\begin{corollary}[Lifted numerical values]\label{cor:lifted-surface-solution}
Under the preceding theorem, let $u_h^\ell=\widehat U\circ F_h$. Then
\begin{equation}\label{eq:lifted-surface-L2}
 \mathbb E\!\left[\|\Pi_0^\Gamma u_h^\ell-u^\ast\|_{L^2(\Gamma)}^2
 \mid\mathscr G_h\right]\le C[\mathfrak R_{M,N,q}+E_{\rm geo}].
\end{equation}
No lifted $H^2$ estimate is asserted without further derivative control of $F_h$.
\end{corollary}
\begin{proof}
Lemma~\ref{lem:derivative-envelope} in ambient dimension three gives $\|\nabla\widehat U\|_\infty\le CqC_B$ for every $q>0$. The mean-value theorem therefore yields
\[
 \|\widehat U\circ F_h-\widehat U|_\Gamma\|_{L^2(\Gamma)}^2
 \le Cq^2C_B^2\varepsilon_X^2\le CE_{\rm geo}.
\]
Apply the $L^2$ contraction of $\Pi_0^\Gamma$, the squared triangle inequality, and the preceding theorem.
\end{proof}

\paragraph{Sufficient geometry accuracy}
An $O(\mathfrak R_{M,N,q})$ bound is preserved if
\begin{equation}\label{eq:geometry-general-compatibility}
 C_B^2(\varepsilon_n+\varepsilon_H)^2+
 (q^2C_B^2+\|f^e\|_{W^{1,\infty}}^2)\varepsilon_X^2
 \lesssim\mathfrak R_{M,N,q}.
\end{equation}
This sufficient condition compares theoretical error bounds; it does not justify replacing $\mathfrak R_{M,N,q}$ by a measured reference error.

\begin{corollary}[Uniform-representation specialization]\label{cor:geometry-resolution-compatibility}
Under Theorem~\ref{thm:pointcloud-strang}, additionally assume $I_q^{\rm ext}\le C_I$ and $C_q^{\rm ext}\le C_C$ along the bandwidth sequence. Fix $C_B\ge C_C$, take $q\asymp\sqrt M$, $1\le M\le N$, and suppose $\mathbb E[\varepsilon_{\rm opt}\mid\mathscr G_h] =O(\mathfrak R_{M,N})$, where $\mathfrak R_{M,N}=M^{-1}+\frac{M\log(\mathrm eN)}{N}$. For $u_{M,h}=\Pi_0^\Gamma(\widehat U|_\Gamma)$,
\begin{equation}\label{eq:geometry-compatible-rate}
 \mathbb E[\|u_{M,h}-u^\ast\|_{H^2(\Gamma)}^2\mid\mathscr G_h]
 \le C[\mathfrak R_{M,N}+(\varepsilon_n+\varepsilon_H)^2
                    +M\varepsilon_X^2].
\end{equation}
Sufficient conditions for preserving this rate are
\begin{equation}\label{eq:geometry-compatibility-condition}
 \varepsilon_n+\varepsilon_H\lesssim\mathfrak R_{M,N}^{1/2},
 \qquad\varepsilon_X\lesssim\left(\frac{\mathfrak R_{M,N}}{M}\right)^{1/2}.
\end{equation}
For $M\asymp\left(\frac{N}{\log(\mathrm eN)}\right)^{1/2}$, these become
\begin{equation}\label{eq:geometry-balanced-condition}
 \varepsilon_n+\varepsilon_H\lesssim\left(\frac{\log(\mathrm eN)}{N}\right)^{1/4},
 \qquad\varepsilon_X\lesssim\left(\frac{\log(\mathrm eN)}{N}\right)^{1/2}.
\end{equation}
The expected squared $H^2$ error is then $O(\left(\frac{\log(\mathrm eN)}{N}\right)^{1/2})$, and its root-mean-square is $O(\left(\frac{\log(\mathrm eN)}{N}\right)^{1/4})$. Direct-area sampling requires only the fixed bound $\varepsilon_J\le\varepsilon_J^0<1$; 
transported exact-area sampling requires no Jacobian hypothesis.
\end{corollary}
\begin{proof}
The assumptions bound the first two approximation terms by $CM^{-1}$, keep $B$ fixed, and give $q^2C_B^2\lesssim M$. Substitute into \eqref{eq:pointcloud-strang} and compare the geometry terms with $\mathfrak R_{M,N}$. The balanced choice gives the stated exponents.
\end{proof}
The uniform representation assumptions are not implied by uniform sampling on expanding parameter cubes; otherwise use \eqref{eq:geometry-general-compatibility}.

\paragraph{Reaction--diffusion specialization}
All estimates extend to $\mathcal L_\Gamma=-\Delta_\Gamma+I$: omit the mean-zero conditions and $\Pi_0^\Gamma$, and use $\|e\|_{H^2(\Gamma)}\le C\|\mathcal L_\Gamma e\|_{L^2(\Gamma)}$. The reconstructed residual gains $U\circ F_h$. Since $\|\nabla U\|_\infty\le CqC_B$ for every $q>0$, its consistency defect satisfies $\|U\circ F_h-U|_\Gamma\|_\infty\le CqC_B\varepsilon_X$. Its square is bounded by the location term in \eqref{eq:Egeo-pointcloud}; the zeroth-order residual term obeys the same envelope and covering bounds. Thus both sampling schemes, the lifted $L^2$ estimate, and the geometry-accuracy conditions retain their form.

\section{Numerical experiments}\label{sec:ex}
We examine accuracy, sampling, and geometric consistency for
\begin{equation}\label{eq:num_model}
 \mathcal L_\Gamma u:=-\Delta_\Gamma u+u=f
\end{equation}
on closed surfaces. The reaction term removes the constant nullspace; no mean-zero postprocessing is used. The relevant extensions are Corollary~\ref{cor:general-elliptic} and the reaction--diffusion specialization in Section~\ref{sec:geometry}.

The patchwise and ambient networks use $\tanh$ features with all hidden-weight and bias components sampled independently and uniformly from $[-q,q]$. Patchwise fits use normalized coordinates $\eta\in[-1,1]^2$, with total width $M$ divided equally among the patches; ambient fits use physical Cartesian coordinates. We use $q=0.5$ for the patchwise studies and $q=1$ for the ambient PDE studies. The reconstructed-geometry bandwidth was selected on separate calibration seeds and fixed before evaluation.

The patchwise loss is
\begin{equation}\label{eq:num_objective}
 J(v)=\sum_i\|\mathcal L_\Gamma v_i-f\|_{L^2(\Gamma_i)}^2
 +\sum_e\|[v]\|_{L^2(e)}^2
 +\sum_e\|\partial_{\mu_i}v_i+\partial_{\mu_j}v_j\|_{L^2(e)}^2.
\end{equation}
Both interface penalties have weight one. Uniform reference samples give PDE and interface row weights $\sqrt{\frac{4\sqrt{G_i}}{N_i}}$ and $\sqrt{\frac{2\ell}{N_e}}$, respectively, where $\ell$ is the line Jacobian. Required derivatives are evaluated analytically. The forcing is manufactured on the true surface, with extensions specified in the geometry experiments.

Output coefficients are computed in CPU float64 arithmetic on a MacBook with an Apple M1 Pro chip and 16~GB of memory. We use \texttt{gelsd} with relative singular-value threshold $10^{-12}$. 
The weighted $\ell^1$ coefficient constraints used in the finite-sample analysis are not imposed in these computations.

For a single fitted solution, define
\begin{equation}\label{eq:num_l2}
 E_{L^2}=\frac{\|v-u\|_{L^2(\Gamma)}}{\|u\|_{L^2(\Gamma)}},
\end{equation}
with patchwise integration for patchwise fields and $v=U_h\circ F_h$ for ambient fits, where $F_h:\Gamma\to\Gamma_h$ identifies corresponding points. We also use
\begin{equation}\label{eq:num_graph}
 E_{\rm gr}=\frac{\|U_h|_\Gamma-u\|_{\rm gr}}{\|u\|_{\rm gr}},
 \qquad
 \|z\|_{\rm gr}^2=\|z\|_{L^2(\Gamma)}^2+
                    \|\Delta_\Gamma z\|_{L^2(\Gamma)}^2.
\end{equation}
The graph norm is equivalent to the $H^2(\Gamma)$ norm. Thus $E_{L^2}$ measures pulled-back values, whereas $E_{\rm gr}$ measures the restriction to the true surface. All norms use true-surface area, and $F_h=\operatorname{id}$ for exact geometry.

Unless stated otherwise, reported solution errors, including $E_{\rm num}$ defined in Section~\ref{subsec:num-sphere-bias}, are root mean square (RMS) summaries over twenty independent seeds; the paired sampling control uses three seeds. Tables and figures retain the same error symbols for these summaries. Shaded bands are pointwise 95\% percentile bootstrap confidence intervals from 10,000 resamples of complete seed records, preserving pairing. They quantify uncertainty in the seed summaries; integration accuracy is assessed separately. Evaluation points are separate from training points, and quadrature accuracy is checked by refinement. Integration rules and point-cloud diagnostic statistics are specified locally.

\subsection{Accuracy and sampling on exact surfaces}\label{subsec:num-ex3}
We first test patchwise networks on the exact sphere, standard torus, and deformed torus. The unit sphere uses six patches obtained by normalizing $(\pm1,s,t)$, $(s,\pm1,t)$, and $(s,t,\pm1)$, with $(s,t)\in[-1,1]^2$; edges are paired by equality of their physical images. Its target is $u(x)=\frac{3x_3^2-1}{2}$, with $f=7u$. Both tori use
\begin{equation}\label{eq:num_tori}
 \begin{aligned}
 X(\theta,\phi)&=((1+\rho\cos\theta)\cos\phi,
 (1+\rho\cos\theta)\sin\phi,\rho\sin\theta),\\[-2pt]
 u(X(\theta,\phi))&=\sin(2\theta)\cos\phi,
 \qquad 0\le\theta,\phi<2\pi,
 \end{aligned}
\end{equation}
with $\rho=\frac{1}{4}$ for the standard torus and $\rho=\frac{1}{4}+\frac{1}{20}\cos(3\theta)\cos(2\phi)$ for the deformed torus. Each forcing is manufactured using that surface's exact metric. A $2\times2$ angular partition gives four patches for each torus, with $\theta=\frac{\pi}{2}(2i+1+\eta_1)$ and $\phi=\frac{\pi}{2}(2j+1+\eta_2)$ for $i,j\in\{0,1\}$. Opposite edges of adjacent patches are paired with the same edge parameter and periodic indexing. All fits and evaluations in this subsection use exact geometry. For evaluation, patch and interface integrals use $128\times128$ tensor Gauss and 256-point Gauss rules, checked against $64\times64$ and 128-point rules, respectively.

For the three-surface comparison, we use $M\in\{240,480,960\}$, $N_i=2048$ interior points per patch, and $N_e=256$ points per interface. Bandwidth scans using manufactured-solution errors on calibration seeds 20000--20004 selected $q=0.5$, which was fixed before evaluation on twenty separate seeds. Table~\ref{tab:num_ex1} shows decreasing errors with width on all three surfaces. The sphere has the largest errors under the chosen targets, charts, and sampling settings.

\begin{table}[htbp]\centering\small
\caption{Relative $L^2$ errors on three exact surfaces at different widths. Entries are RMS over twenty seeds.}\label{tab:num_ex1}
\begin{tabular}{rccc}\toprule
$M$ & Sphere & Torus & Deformed torus\\\midrule
240 & $2.90\times10^{-2}$ & $4.77\times10^{-3}$ & $6.12\times10^{-3}$ \\
480 & $2.89\times10^{-3}$ & $7.15\times10^{-6}$ & $1.03\times10^{-5}$ \\
960 & $2.26\times10^{-4}$ & $2.11\times10^{-7}$ & $2.91\times10^{-7}$ \\
\bottomrule\end{tabular}\end{table}

We next vary width and sampling on the exact standard torus. We fix $q=0.5$ and use the same widths, $N_i\in\{240,960,3840,7680\}$ interior points per patch, and $N_e=\max\{64,\frac{N_i}{4}\}$ points per interface. Features and samples use nested prefixes within paired seed streams. Table~\ref{tab:num_ex3} reports the errors. On the last doubling of $N_i$, the ratios of the new RMS error to the preceding value are approximately $0.985$, $0.993$, and $0.947$ for $M=240$, $480$, and $960$, indicating weaker sampling sensitivity at the larger sample counts.

\begin{table}[htbp]\centering\small

\caption{Relative $L^2$ errors under width and sampling variation on the exact standard torus (twenty-seed RMS).}\label{tab:num_ex3}
\begin{tabular}{rcccc}\toprule
$M\backslash N_i$ & 240 & 960 & 3840 & 7680\\\midrule
240 & $1.13\times10^{-2}$ & $5.78\times10^{-3}$ & $5.40\times10^{-3}$ & $5.32\times10^{-3}$ \\
480 & $5.62\times10^{-5}$ & $8.26\times10^{-6}$ & $5.53\times10^{-6}$ & $5.49\times10^{-6}$ \\
960 & $5.90\times10^{-6}$ & $3.76\times10^{-7}$ & $1.76\times10^{-7}$ & $1.67\times10^{-7}$ \\
\bottomrule\end{tabular}\end{table}

\subsection{An analytic sphere bias and error plateau}\label{subsec:num-sphere-bias}
This experiment separates the continuous effect of changing geometry from the numerical error in solving the changed problem. The true surface is $\Gamma=\mathbb S^2$, with $u(x)=\frac{3x_3^2-1}{2}$ and $f=7u$. The computational surface is $\Gamma_R=R\mathbb S^2$, where $R=1+\delta$ and $F_R(x)=Rx$. The forcing extension is fixed as $f^e(y)=7u(\frac{y}{|y|})$, independently of $R$.

Let $w_R$ denote the exact continuous solution on the computational sphere, before any network discretization:
\begin{equation}\label{eq:num_sphere_perturbed}
 (-\Delta_{\Gamma_R}+1)w_R=f^e\quad\hbox{on }\Gamma_R.
\end{equation}
Since $-\Delta_\Gamma u=6u$ and the Laplacian scales by $R^{-2}$,
\[
 (-\Delta_{\Gamma_R}+1)\left[u\left(\frac{y}{R}\right)\right]
   =\left(\frac{6}{R^2}+1\right)u\left(\frac{y}{R}\right),\qquad y\in\Gamma_R.
\]
Matching the prescribed forcing $7u(\frac{y}{R})$ therefore gives the unique continuous solution
\begin{equation}\label{eq:num_sphere_bias}
 \begin{aligned}
 w_R(y)&=\alpha_Ru\left(\frac{y}{R}\right),\qquad \alpha_R=\frac{7R^2}{R^2+6},\\
 B_R&:=\frac{\|w_R\circ F_R-u\|_{L^2(\Gamma)}}{\|u\|_{L^2(\Gamma)}}
     =\frac{6|R^2-1|}{R^2+6}.
 \end{aligned}
\end{equation}
Here $\alpha_R$ is an analytic amplitude factor determined by the radius, not a fitted network coefficient; $B_R$ is the continuous geometric bias relative to the original solution.

For each $R$ and width $M$, an ambient network $U_R$ is fitted using the residual $(-\Delta_{\Gamma_R}+1)U_R-f^e$ at points on $\Gamma_R$. Neither $u$ nor $w_R$ supplies solution-value training labels. Evaluation compares $U_R(Rx)$ with $u(x)$ and with $w_R(Rx)$ for $x\in\Gamma$. The first comparison is $E_{L^2}$ from \eqref{eq:num_l2}; the second defines the numerical error
\begin{equation}\label{eq:num_sphere_errors}
 E_{\rm num}
 =\frac{\|U_R\circ F_R-w_R\circ F_R\|_{L^2(\Gamma)}}{\|u\|_{L^2(\Gamma)}}.
\end{equation}
Both use the original target norm as denominator. The decomposition
\[
 U_R\circ F_R-u=(U_R\circ F_R-w_R\circ F_R)+(\alpha_R-1)u
\]
gives
\begin{equation}\label{eq:num_sphere_triangle}
 |E_{L^2}-B_R|\le E_{\rm num}.
\end{equation}
Because $B_R$ is deterministic, the same bound holds for the reported RMS summaries. The squared error contains a cross term, so $B_R$ is not a lower bound for every finite-width approximation.

\begin{figure}[htbp]
 \centering
 \begin{subfigure}[t]{.48\linewidth}
  \centering
  \includegraphics[width=\linewidth]{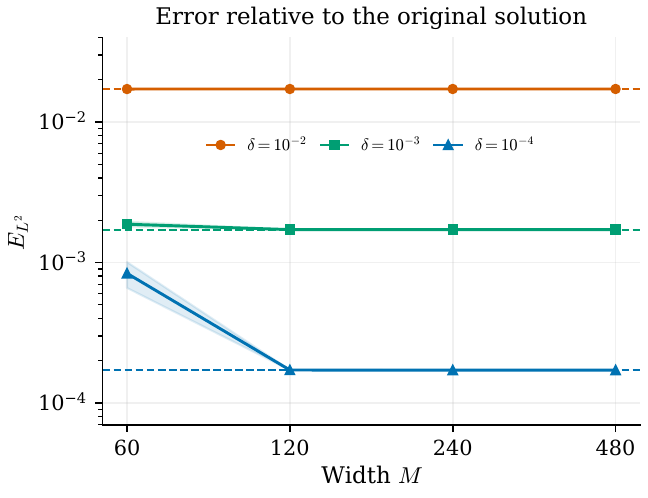}
  \caption{Original-solution error $E_{L^2}$.}\label{fig:num_sphere_bias:a}
 \end{subfigure}\hfill
 \begin{subfigure}[t]{.48\linewidth}
  \centering
  \includegraphics[width=\linewidth]{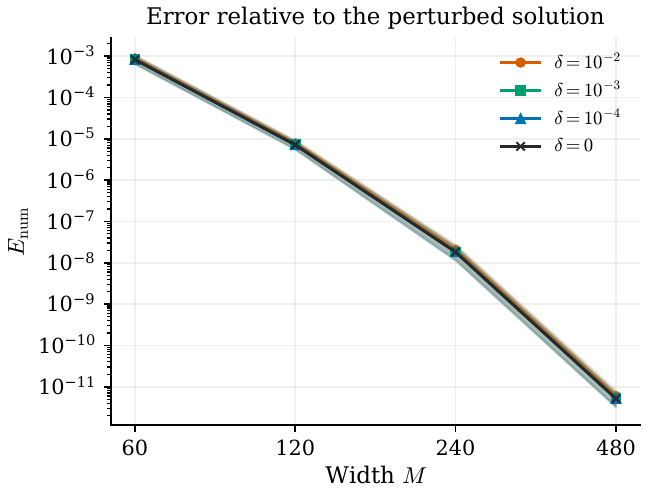}
  \caption{Perturbed-solution error $E_{\rm num}$.}\label{fig:num_sphere_bias:b}
 \end{subfigure}
 \caption{Solution errors on perturbed spheres (twenty-seed RMS).}
 \label{fig:num_sphere_bias}
\end{figure}

We fix $q=1$ and $N=8192$ true-area samples transported by $F_R$, and vary $M\in\{60,120,240,480\}$ and $\delta\in\{0,10^{-2},10^{-3},10^{-4}\}$ over twenty paired seeds. Features have nested width prefixes; samples and features are shared across radii, and coefficients are refitted at every setting. Evaluation uses Gauss--Legendre quadrature in height and a periodic trapezoidal rule in azimuth, checked by increasing node counts. In Figure~\ref{fig:num_sphere_bias:a}, dashed lines show the continuous biases $B_R$. Figure~\ref{fig:num_sphere_bias:b} also includes the exact-geometry reference $R=1$.

For $\delta=10^{-4}$, $B_R=1.7143224\times10^{-4}$. Increasing $M$ from 60 to 480 reduces the reported $E_{\rm num}$ from $8.26\times10^{-4}$ to $5.17\times10^{-12}$ (Figure~\ref{fig:num_sphere_bias:b}), while the reported $E_{L^2}$ approaches $B_R$ (Figure~\ref{fig:num_sphere_bias:a}). Thus the perturbed-sphere problem is solved increasingly accurately, but additional width cannot remove its continuous bias relative to the original problem. Since $B_R=\frac{12}{7}|\delta|+O(\delta^2)$, this family has first-order norm bias and second-order squared bias. For relative accuracy $\eta$, it suggests making $|\delta|$ small compared with $\frac{7\eta}{12}$ before further reducing numerical error. 
Location and curvature change together: $\varepsilon_X=|\delta|$, $\varepsilon_n=0$, and $\varepsilon_H=\left|\frac{\delta}{1+\delta}\right|$.

\subsection{Reconstructed surfaces and sampling laws}\label{subsec:num-ex4}

\begin{figure}[htbp]
 \centering

 \begin{subfigure}[t]{.32\linewidth}
  \centering\includegraphics[width=\linewidth]{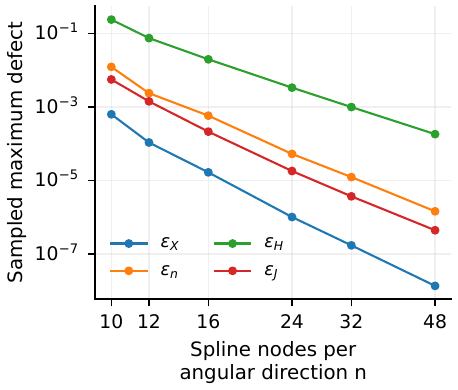}
  \caption{Sampled geometric errors.}\label{fig:num_geometry:a}
 \end{subfigure}\hfill
 \begin{subfigure}[t]{.32\linewidth}
  \centering\includegraphics[width=\linewidth]{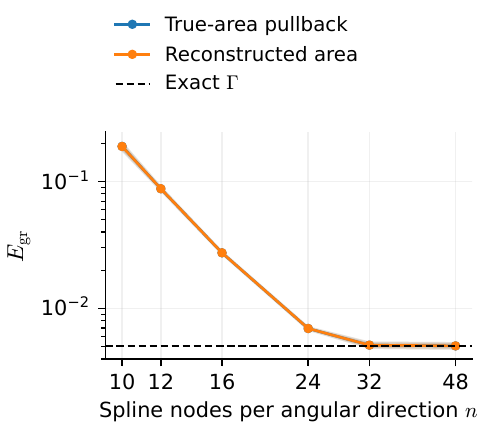}
  \caption{Restriction to $\Gamma$: $E_{\rm gr}$.}\label{fig:num_geometry:c}
 \end{subfigure}\hfill
 \begin{subfigure}[t]{.32\linewidth}
  \centering\includegraphics[width=\linewidth]{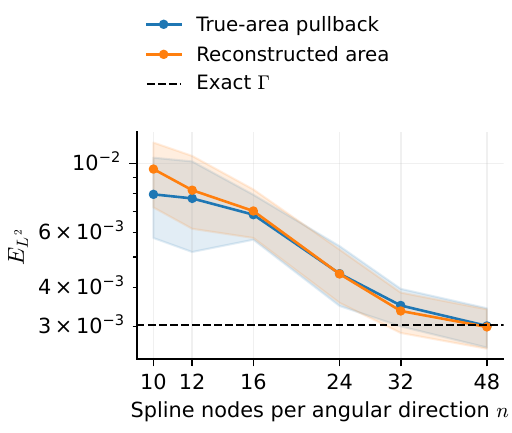}
  \caption{Pulled-back values: $E_{L^2}$.}\label{fig:num_geometry:d}
 \end{subfigure}
 \caption{Deformed-torus refinement under two sampling laws: (a) sampled geometric maxima; (b), (c) RMS solution errors over twenty seeds.}
 \label{fig:num_geometry}
\end{figure}

We next test geometric refinement and sampling on the deformed torus defined in Section~\ref{subsec:num-ex3}, with the same target and exact-surface forcing. We replace the tube radius by
\[
 \rho_h=\frac{1}{4}+\frac{1}{20}
 (I_n\cos(3\cdot))(\theta)(I_n\cos(2\cdot))(\phi),
 \qquad n\in\{10,12,16,24,32,48\},
\]
where $I_n$ is periodic quintic spline interpolation with spacing $h=\frac{2\pi}{n}$. The reconstructed surfaces are $C^4$. Spline coefficient bounds give $0<\rho_h<1$, ensuring regular embeddings. Correspondence preserves angles: $F_h(X(\theta,\phi))=X_h(\theta,\phi)$. The fixed tube-angle extension satisfies $f^e\circ F_h=f$; the forcing is not remanufactured on $\Gamma_h$. Figure~\ref{fig:num_geometry:a} reports refined-grid maxima of the position, normal, curvature, and area-Jacobian errors as $\varepsilon_X,\varepsilon_n,\varepsilon_H,\varepsilon_J$. These sampled diagnostics do not certify uniform bounds.

\paragraph{Geometry refinement and sampling law}
We compare both sampling laws with exact-geometry fits at $M=960$, $q=1$, and $N=16384$. Both laws fit an ambient $U_h$ on $\Gamma_h$ using $r_h=(-\Delta_{\Gamma_h}+1)U_h-f^e$. True-area pullback draws $x$ uniformly in area on $\Gamma$ and sets $y=F_h(x)$. Reconstructed-area sampling draws $y$ uniformly in area on $\Gamma_h$. We use area rejection sampling with squared-residual weights $\frac{|\Gamma|}{N}$ and $\frac{|\Gamma_h|}{N}$, respectively. The corresponding population losses are
\[
 \int_\Gamma |r_h\circ F_h|^2\,\dd A,
 \qquad
 \int_{\Gamma_h}|r_h|^2\,\dd A_h
 =\int_\Gamma|r_h\circ F_h|^2J_{F_h}\,\dd A.
\]
Only the sampling measure changes. Proposition~\ref{prop:surface-measure-consistency} relates these losses by multiplicative Jacobian bounds.

Within each seed, the fits share features and refit coefficients for every geometry and law. The paired exact-geometry reference uses points and the exact operator on $\Gamma$. We evaluate $E_{L^2}$ and $E_{\rm gr}$ as defined in \eqref{eq:num_l2} and \eqref{eq:num_graph}, respectively. Their evaluation uses true-area composite Gauss quadrature, checked by increasing node counts. For $e=U_h|_\Gamma-u$ and $r_\Gamma=(-\Delta_\Gamma+1)U_h-f$, integration by parts gives
\begin{equation}\label{eq:num_energy}
 J_\Gamma:=\|r_\Gamma\|_{L^2(\Gamma)}^2
 =\|e\|_{\rm gr}^2+2\|\nabla_\Gamma e\|_{L^2(\Gamma)}^2,
 \qquad \|e\|_{\rm gr}^2\le J_\Gamma\le2\|e\|_{\rm gr}^2.
\end{equation}
This identity controls the restriction error.

Figure~\ref{fig:num_geometry} shows comparable refinement trends under both laws; dashed lines are exact-geometry fits. For true-area pullback, refinement from $n=10$ to $48$ reduces $E_{\rm gr}$ from $1.89\times10^{-1}$ to $5.07\times10^{-3}$, near the reference $5.08\times10^{-3}$. The corresponding $E_{L^2}$ decreases from $7.95\times10^{-3}$ to $3.00\times10^{-3}$, near the reference $3.02\times10^{-3}$. Comparable trends do not imply identical estimators. The references retain finite-width, sampling, and numerical-solution effects.

\begin{figure}[htbp]
 \centering
 \begin{subfigure}[t]{.4\linewidth}
  \centering
  \includegraphics[width=\linewidth]{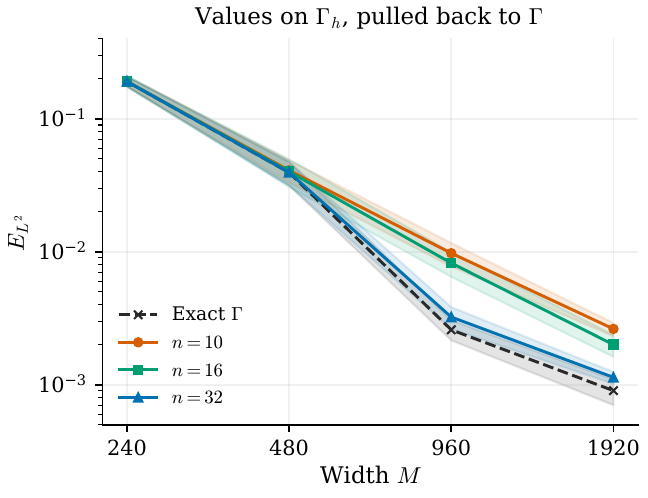}
  \caption{Lifted $L^2$ error $E_{L^2}$.}\label{fig:num_width_geometry:a}
 \end{subfigure}\hfill
 \begin{subfigure}[t]{.4\linewidth}
  \centering
  \includegraphics[width=\linewidth]{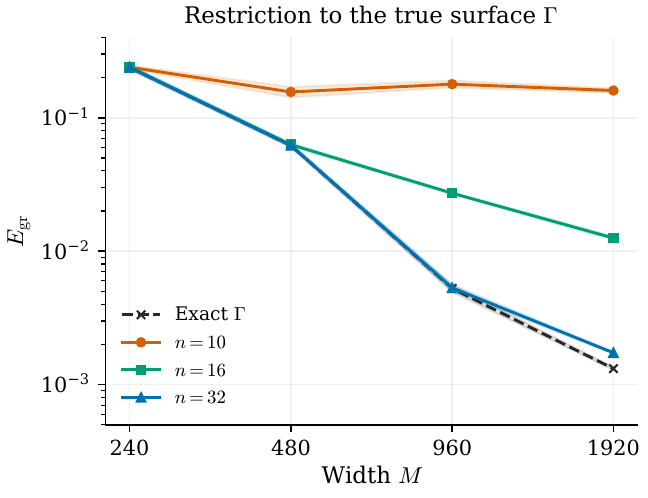}
  \caption{Restriction graph error $E_{\rm gr}$.}\label{fig:num_width_geometry:b}
 \end{subfigure}
 \caption{Width and geometry dependence of solution errors on the deformed torus (twenty-seed RMS).}
 \label{fig:num_width_geometry}
\end{figure}

\paragraph{Width and geometric resolution}
We vary $M\in\{240,480,960,1920\}$ on exact geometry and spline surfaces with $n\in\{10,16,32\}$. Here $q=1$ and $N=16384$. This comparison uses true-area pullback sampling and twenty paired seeds, separate from the preceding study. Features and samples are shared across geometry levels, with nested feature prefixes across widths. Coefficients are refitted at every setting using its surface and operator. Evaluation follows the conventions stated at the start of Section~\ref{sec:ex}. In Figure~\ref{fig:num_width_geometry}, solid curves use reconstructed geometry and dashed curves use exact geometry.

At $n=10$, $E_{\rm gr}$ is $0.156$, $0.179$, and $0.160$ for $M=480,960,1920$, with no sustained decrease. Over the same width range, the exact-geometry $E_{\rm gr}$ falls from $6.19\times10^{-2}$ to $1.32\times10^{-3}$, about 47-fold. At fixed $M=1920$, refining the geometry from $n=10$ to $32$ reduces $E_{\rm gr}$ from $0.160$ to $1.73\times10^{-3}$, about 92-fold. Meanwhile, at $n=10$, increasing $M$ from $480$ to $1920$ reduces $E_{L^2}$ from $4.10\times10^{-2}$ to $2.63\times10^{-3}$. Over these widths, the restriction graph error plateaus while the pulled-back $L^2$ error continues to decrease. Unlike the sphere example, these results do not isolate a continuous solution bias. Ambient extension, finite sampling, and numerical fitting also affect the errors.

\paragraph{A paired sampling control}
At $M=1920$ and $q=1$, we double the sample count from 16384 to 32768 for exact geometry and $n=10,16$. The same three seeds, fixed features, and nested samples are used on both sides of each comparison. Table~\ref{tab:num_sampling_double} reports RMS over these three seeds, not over the twenty seeds of Figure~\ref{fig:num_width_geometry}.

\begin{table}[htbp]
 \centering\small
 
 \caption{Paired sample doubling with true-area pullback on the deformed torus (RMS over three paired seeds).}
 \label{tab:num_sampling_double}
 \begin{tabular}{lcccc}\toprule
 & \multicolumn{2}{c}{$E_{L^2}$}
 & \multicolumn{2}{c}{$E_{\rm gr}$}\\
 Geometry & $N=16384$ & $N=32768$ & $N=16384$ & $N=32768$\\\midrule
 Exact $\Gamma$ & $1.041\times10^{-3}$ & $5.241\times10^{-4}$
 & $1.352\times10^{-3}$ & $1.297\times10^{-3}$\\
 $n=10$ & $3.180\times10^{-3}$ & $1.848\times10^{-3}$
 & $1.716\times10^{-1}$ & $1.671\times10^{-1}$\\
 $n=16$ & $2.212\times10^{-3}$ & $9.815\times10^{-4}$
 & $1.165\times10^{-2}$ & $1.141\times10^{-2}$\\
 \bottomrule\end{tabular}
\end{table}

Sample doubling reduces the reported $E_{L^2}$ by approximately 50\%, 42\%, and 56\% for exact geometry, $n=10$, and $n=16$, respectively, but reduces the reported $E_{\rm gr}$ by only 4.0\%, 2.6\%, and 2.1\%. For the same three seeds at $N=32768$, increasing $M$ from 960 to 1920 changes the reported $n=10$ graph error only from $0.1711$ to $0.1671$, whereas the exact-geometry values decrease from $4.688\times10^{-3}$ to $1.297\times10^{-3}$. The coarse-geometry graph plateau thus persists in this larger-sample control. Together with the refinement study, these controls show that geometric refinement markedly improves graph-norm accuracy, while the width and sample doublings yield only small improvements on the coarse surface.

\subsection{Point-cloud geometry and fitted-network residuals}\label{subsec:num-ex6}
Fitting and evaluation points remain on the true standard torus, with $F_h=\operatorname{id}_\Gamma$ and exact area sampling. Independent coordinate clouds supply only normal and curvature estimates $n_h,H_h$ in the training operator $\mathcal L_{\Gamma,h}:=-\Delta_{\Gamma,h}+I$. The target and forcing are those of~\eqref{eq:num_tori} on this torus.

At each query, the 64 nearest cloud points define a weighted principal component analysis (PCA) frame and a scaled cubic graph with ten monomials. The weight at distance $d$ from the query is $\exp[-4(\frac{d}{r_k})^2]$, where $r_k$ is the farthest-neighbor distance; graph derivatives yield $n_h,H_h$~(\cite{Cazals2005fitting}). Only cloud coordinates enter the local geometry fit. Before reporting geometric errors or componentwise defects, we align orientations by replacing $(n_h,H_h)$ with $(s n_h,s H_h)$, where $s=1$ if $n\cdot n_h\ge0$ and $s=-1$ otherwise. This simultaneous sign change leaves the operator unchanged.

We pair cloud sizes 4096, 16384, and 65536 with an exact-geometry reference over twenty seeds, at $M=960$, $N=16384$, and $q=1$. The fits share features, PDE samples, and forcing. The clouds are nested and independent of features and PDE samples; coefficients are refitted at each size. Solution errors use composite Gauss quadrature on $\Gamma$, checked by increasing node counts. Geometry and residual diagnostics use 65536 additional independent true-area Monte Carlo (MC) points.

In Table~\ref{tab:num_r51_cloud}, geometry columns average per-cloud spatial RMS errors arithmetically over the twenty seeds. These diagnostics do not verify the theory's $L^\infty$ hypotheses. Solution errors use the RMS convention stated at the start of Section~\ref{sec:ex}. The exact-geometry reference uses exact normal and curvature fields. Geometry and solution errors decrease with cloud refinement: $E_{L^2}$ falls from $3.15\times10^{-2}$ to $1.75\times10^{-4}$. The gap from the exact-geometry reference $1.72\times10^{-8}$ indicates the remaining effect of field estimation.

\begin{table}[htbp]\centering\small

\caption{Point-cloud errors on the standard torus (twenty seeds): mean spatial RMS geometry errors and RMS relative solution errors.}\label{tab:num_r51_cloud}
\begin{tabular}{rcccc}\toprule
Cloud size & \shortstack{Normal\\spatial RMS} & \shortstack{Curvature\\spatial RMS} & $E_{L^2}$ & $E_{\rm gr}$\\\midrule
4096 & $4.60\times10^{-3}$ & $2.37\times10^{-1}$ & $3.15\times10^{-2}$ & $7.13\times10^{-3}$ \\
16384 & $5.33\times10^{-4}$ & $5.62\times10^{-2}$ & $2.41\times10^{-3}$ & $7.89\times10^{-4}$ \\
65536 & $6.48\times10^{-5}$ & $1.38\times10^{-2}$ & $1.75\times10^{-4}$ & $4.58\times10^{-5}$ \\
Exact & -- & -- & $1.72\times10^{-8}$ & $2.60\times10^{-8}$ \\
\bottomrule\end{tabular}\end{table}

\paragraph{Two residuals of the same fitted network}
After fitting, hold $U_h$ fixed and evaluate both operators at the same independent points on $\Gamma$. Define
\[
 \begin{gathered}
 r_\Gamma=\mathcal L_\Gamma U_h-f,\qquad
 r_h=\mathcal L_{\Gamma,h}U_h-f,\qquad d_h=r_h-r_\Gamma,\\
 J_\Gamma=\|r_\Gamma\|_2^2,\quad J_h=\|r_h\|_2^2,
 \end{gathered}
\]
where $\|\cdot\|_2$ denotes $L^2(\Gamma)$ in this subsection. The identity $r_\Gamma=r_h-d_h$ gives
\begin{equation}\label{eq:num_r51_residual_identity}
 J_\Gamma=J_h+\|d_h\|_2^2-2\langle r_h,d_h\rangle,
 \qquad J_\Gamma\le2J_h+2\|d_h\|_2^2.
\end{equation}
Here $J_h$ is an independently evaluated residual integral, not the training loss. On the coarsest cloud, its mean is $6.68\times10^{-3}$, while the mean $J_\Gamma$ is $5.53\times10^{-1}$ (Table~\ref{tab:num_r51_residual}). The squared defect and its signed cross term with $r_h$ account for this gap. Together with~\eqref{eq:num_energy}, this illustrates the reaction--diffusion version of~\eqref{eq:actual-network-defect}. No coefficient-radius assumption is needed. The diagnostic requires exact geometry; the coordinate cloud alone does not provide it. For every fitted network, the MC relative standard errors of $J_\Gamma$, $J_h$, and $\|d_h\|_2^2$ are below $1.35\%$. Rounding may prevent exact closure of the displayed identity.

\begin{table}[htbp]\centering\small

\caption{Residual decomposition on the standard torus. Entries are arithmetic means of unnormalized integrals over twenty seeds.}
\label{tab:num_r51_residual}
\begin{tabular}{rcccc}\toprule
Cloud size & $J_\Gamma$ & $J_h$ & $\|d_h\|_2^2$ & $-2\langle r_h,d_h\rangle$\\\midrule
4096 & $5.53\times10^{-1}$ & $6.68\times10^{-3}$ & $5.60\times10^{-1}$ & $-1.29\times10^{-2}$ \\
16384 & $6.77\times10^{-3}$ & $3.17\times10^{-4}$ & $7.06\times10^{-3}$ & $-6.11\times10^{-4}$ \\
65536 & $2.28\times10^{-5}$ & $7.18\times10^{-6}$ & $2.95\times10^{-5}$ & $-1.38\times10^{-5}$ \\
\bottomrule\end{tabular}\end{table}

\begin{figure}[htbp]\centering
 
 \includegraphics[width=.4\linewidth]{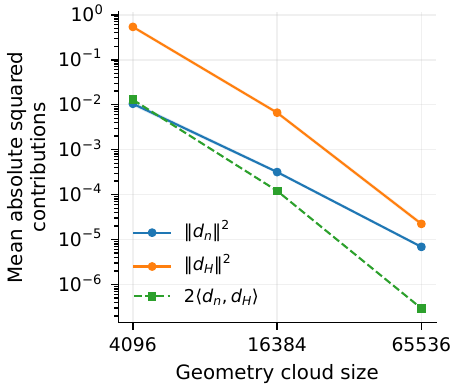}
 \caption{Squared $L^2$ norms of normal and curvature defects and their signed cross term (twenty-seed arithmetic means).}
 \label{fig:num_r51_cloud}
\end{figure}

Since locations, reaction, and source data agree, the defect splits as
\begin{equation}\label{eq:num_r51_split}
 \begin{aligned}
 d_n&=(n_hn_h^\top-nn^\top):D^2U_h
       +2H(n_h-n)\cdot\nabla U_h,\\
 d_H&=2(H_h-H)n_h\cdot\nabla U_h,\qquad d_h=d_n+d_H,\\
 \|d_h\|_2^2&=\|d_n\|_2^2+\|d_H\|_2^2
              +2\langle d_n,d_H\rangle.
 \end{aligned}
\end{equation}
In Figure~\ref{fig:num_r51_cloud}, the mean $\|d_H\|_2^2$ exceeds the mean $\|d_n\|_2^2$ at all tested cloud sizes. Both squared terms decrease under refinement. These are operator-defect components, not percentages of the solution error. Their attribution depends on the orientation convention, splitting, and fitted network. The curves show arithmetic seed means of squared $L^2$ norms and the signed cross term. Bootstrap bands apply to the mean squared norms; the cross term has no band.

\section{Conclusions}\label{sec:conclusion}

We established width-independent \(L^2\) transmission stability for patchwise randomized neural networks and derived finite-sample error estimates for both patchwise and ambient formulations. For reconstructed surfaces, the estimates quantify the effects of location, normal, and curvature errors and identify sufficient conditions under which geometric perturbations do not change the order of the error bounds obtained with exact geometry.

The numerical comparisons also distinguish accuracy in different norms. The sphere example separates continuous geometric bias from numerical error. On the tested coarse torus geometries, increasing width or sample size gives limited improvement in restriction graph accuracy, while lifted $L^2$ accuracy can still improve substantially. These finite-resolution torus plateaus do not identify a continuous geometric bias. The point-cloud tests further show that a small residual formed with estimated geometric fields can coexist with a much larger residual for the true surface equation.

The deterministic residual comparison is available without a coefficient-radius assumption, but it uses reference geometry. Developing computable criteria for choosing between geometric refinement, feature enrichment, and additional sampling when such reference data are unavailable remains an open direction.

\appendix

\section{Finite-dimensional \texorpdfstring{broken-$H^2$}{broken-H2} stability}\label{app:conditional-H2}
The patchwise $L^2$ stability estimate admits a refinement in the broken $H^2$ norm.  Unlike Theorem~\ref{thm:atlas-L2-stability}, the resulting constant contains a finite-dimensional trace inverse factor that may depend on the network width and hidden-feature realization.  The existence of the lifting and of the inverse constant is automatic; only width-uniform control is not asserted.

Let
\[
 \mathcal X:=\prod_{i=1}^JH^2(D_i),
 \qquad
 \mathcal B_{\rm tr}\bm w:=\big([w]_e,[\partial_\mu w]_e\big)_{e\in\mathcal E}.
\]
Denote the trace range by
\[
 \mathcal Z_{\rm tr}:=\operatorname{Range}(\mathcal B_{\rm tr})
\]
and equip it with the quotient norm
\begin{equation}\label{eq:trace-quotient-norm}
 \|h\|_{\mathcal Z_{\rm tr}}
 :=\inf\{\|\bm w\|_{\bm H^2(\mathcal D)}:\mathcal B_{\rm tr}\bm w=h\}.
\end{equation}
On every smooth interface segment, the value and conormal traces have $H^{3/2}$ and $H^{1/2}$ regularity, respectively. Compatibility at junctions is encoded in the range $\mathcal Z_{\rm tr}$; traces on separate edges are not prescribed independently.

\begin{lemma}[Stable mean-zero lifting of transmission traces]\label{lem:H2-lifting}
There exists a bounded linear map
\[
 \mathcal R_0:\mathcal Z_{\rm tr}\longrightarrow\mathcal X
\]
such that $\mathcal B_{\rm tr}(\mathcal R_0h)=h$, the associated broken physical function has zero surface mean, and
\begin{equation}\label{eq:H2-lifting-bound}
 \|\mathcal R_0h\|_{\bm H^2(\mathcal D)}
 \le C_{\rm lift}\|h\|_{\mathcal Z_{\rm tr}}.
\end{equation}
\end{lemma}
\begin{proof}
Restrict $\mathcal B_{\rm tr}$ to $\ker(\mathcal B_{\rm tr})^\perp$.  Its inverse onto $\mathcal Z_{\rm tr}$ realizes the quotient norm in \eqref{eq:trace-quotient-norm}.  Subtracting the common physical mean preserves all jumps and is bounded in $\mathcal X$, which gives the required mean-zero lifting.
\end{proof}

For fixed hidden features $\Theta$ and widths $\bm M$, let $\mathcal N_{\bm M,\Theta}$ denote the full patchwise fixed-feature linear span (without the coefficient-radius restriction) and define its finite-dimensional trace space
\[
 \mathcal Z_{\bm M,\Theta}
 :=\mathcal B_{\rm tr}(\mathcal N_{\bm M,\Theta})
 \subset\mathcal Z_{\rm tr}.
\]
Define the associated trace inverse constant by
\begin{equation}\label{eq:Cinv-definition}
 C_{\rm inv}(\bm M,\Theta)
 :=\sup_{0\ne h\in\mathcal Z_{\bm M,\Theta}}
 \frac{\|h\|_{\mathcal Z_{\rm tr}}}
 {\left(\sum_{e\in\mathcal E}\|h_e^0\|_{L^2(e)}^2+
 \sum_{e\in\mathcal E}\|h_e^\mu\|_{L^2(e)}^2\right)^{1/2}}.
\end{equation}
If $\mathcal Z_{\bm M,\Theta}=\{0\}$, set $C_{\rm inv}=0$. Otherwise, because $\mathcal Z_{\bm M,\Theta}$ is finite dimensional and the denominator is a norm on this trace space, norm equivalence gives
\[
 C_{\rm inv}(\bm M,\Theta)<\infty
\]
for every fixed $(\bm M,\Theta)$.  No bound uniform in $\bm M$ or $\Theta$ is implied.

\begin{lemma}[Broken-to-global $H^2$ gluing]\label{lem:H2-gluing}
Let $\bm w\in\prod_iH^2(D_i)$ satisfy $[w]_e=0$ and $[\partial_\mu w]_e=0$ on every interface. Then the physical patch functions glue to a global $w\in H^2(\Gamma)$ and
\[
 \|w\|_{H^2(\Gamma)}\le C_{\mathcal A}\|\bm w\|_{\bm H^2(\mathcal D)}.
\]
Conversely, the broken norm of a global $H^2(\Gamma)$ function is bounded by its global norm, with a constant depending only on the fixed patch decomposition.
\end{lemma}
\begin{proof}
Equality of the value traces gives matching tangential derivatives, while agreement of the derivatives with respect to a common conormal supplies the remaining first-order trace component.  The standard piecewise-$H^2$ gluing criterion then yields a global $H^2$ function; see \cite{Grisvard1985}.  Fixed chart regularity and the finite decomposition give the norm equivalence.
\end{proof}

\begin{theorem}[Finite-dimensional broken-$H^2$ residual stability]\label{thm:conditional-H2-app}
Let $\bm v\in\mathcal V_{\bm M,q,C_B}$ and set $\bm e=\Pi_0\bm v-\bm u^\ast$.  For every fixed hidden-feature realization,
\begin{equation}\label{eq:H2-finite-dimensional-app}
 \|\bm e\|_{\bm H^2(\mathcal D)}^2
 \le C\bigl(1+C_{\rm inv}(\bm M,\Theta)^2\bigr)
 \mathcal J_{\mathcal A}(\bm v).
\end{equation}
\end{theorem}
\begin{proof}
Let $h:=\mathcal B_{\rm tr}\bm e=\mathcal B_{\rm tr}\bm v$ and $\bm z:=\mathcal R_0h$.  Then $\bm e_0:=\bm e-\bm z$ has zero transmission traces and zero mean, so Lemma~\ref{lem:H2-gluing} and the closed-surface graph estimate imply
\[
 \|\bm e_0\|_{\bm H^2(\mathcal D)}
 \le C\left[\left(\sum_i\|\mathcal G_ie_i\|_{L^2(D_i)}^2\right)^{1/2}
 +\|\bm z\|_{\bm H^2(\mathcal D)}\right].
\]
By Lemma~\ref{lem:H2-lifting} and \eqref{eq:Cinv-definition}, $\|\bm z\|_{\bm H^2}\le C C_{\rm inv}(\bm M,\Theta)$ times the $L^2$ norm of the jumps in values and conormal derivatives. The triangle inequality and the definition of $\mathcal J_{\mathcal A}$ give \eqref{eq:H2-finite-dimensional-app}.
\end{proof}

\end{document}